\documentclass[11pt,letterpaper]{article}

\usepackage[T1]{fontenc}
\usepackage[margin=1in]{geometry}
\usepackage{amsmath,amsthm}
\usepackage{newtxtext,newtxmath}
\usepackage{graphicx,booktabs,xcolor,float,placeins}
\usepackage{algorithm,algpseudocode}
\usepackage{tikz}
\usetikzlibrary{arrows.meta}
\usepackage[font=small,labelfont=bf]{caption}
\usepackage[numbers,square]{natbib}
\newcommand{\BIBand}{and}

\usepackage[hidelinks]{hyperref}
\hypersetup{
  pdftitle={Two-Stage Matroid Selection under Distributional Ambiguity and Tail Risk},
  pdfauthor={Yang Zhou, Yining Gu, Donglei Du, Hailin Sun},
  pdfkeywords={Two-stage matroid selection, Distributional ambiguity, Conditional value-at-risk, Approximation algorithms}
}

\theoremstyle{plain}
\newtheorem{theorem}{Theorem}
\newtheorem{lemma}[theorem]{Lemma}
\newtheorem{proposition}[theorem]{Proposition}

\theoremstyle{definition}
\newtheorem{definition}[theorem]{Definition}
\newtheorem{assumption}{Assumption}

\newtheorem{remark}[theorem]{Remark}
\newlength{\TSMSresultstablewidth}
\title{\bfseries\LARGE Two-Stage Matroid Selection under\\[2pt]
  Distributional Ambiguity and Tail Risk}
\author{%
  Yang Zhou\,\thanks{School of Mathematics and Statistics, Shandong Normal University. \href{mailto:zhouyang@sdnu.edu.cn}{\texttt{zhouyang@sdnu.edu.cn}}}\qquad
  Yining Gu\,\thanks{School of Physical and Mathematical Sciences, Nanjing Tech University. \href{mailto:YiningGu@163.com}{\texttt{YiningGu@163.com}}}\qquad
  Donglei Du\,\thanks{Faculty of Management, University of New Brunswick, Fredericton, Canada. \href{mailto:ddu@unb.ca}{\texttt{ddu@unb.ca}}}\qquad
  Hailin Sun\,\thanks{\raggedright\hangindent=1.8em Key Laboratory of NSLSCS, Ministry of Education, School of Mathematical Sciences, Nanjing Normal University. \textit{Corresponding author.} \href{mailto:hlsun@njnu.edu.cn}{\texttt{hlsun@njnu.edu.cn}}}}
\date{\vspace{-2em}}

\begin{document}
\begingroup
\makeatletter
\renewcommand{\@fnsymbol}[1]{\ifcase#1\or\textdagger\or\textdaggerdbl\or\textsection\or\textasteriskcentered\fi}
\makeatother
\maketitle
\endgroup

\begingroup
\setlength{\leftmargini}{1em}
\begin{abstract}
We study two-stage selection under a shared matroid constraint, with known rewards for early choices and uncertain rewards revealed before later choices. We show that matroids are exactly the independence systems for which the comonotonic coupling of any finitely supported nonnegative candidate marginals minimizes expected recourse for all feasible first-stage decisions over the corresponding stochastic-dominance envelope. On finite product spaces, a prescribed comonotonic law minimizes the expectation of every nondecreasing submodular objective over a closed ambiguity set if and only if it is admissible and its marginals are stochastically least. For matroid recourse, this condition gives a common worst distribution for expectation and lower-tail conditional value-at-risk (CVaR). With finitely supported least marginals, both robust models reduce exactly to stochastic selection problems with a scenario count linear in the total support size of these marginals.

For general matroids, we derive structure-dependent approximation guarantees. Two scenarios admit an exact polynomial-time algorithm, whereas three rule out a deterministic PTAS even for graphic matroids unless $P=NP$. Under cardinality constraints, we give a deterministic EPTAS and show that a deterministic FPTAS would imply $P=NP$. Fixed-marginal experiments illustrate computational performance and the tradeoff between mean rewards and lower-tail protection.

\medskip
{\footnotesize\noindent\textbf{Keywords.} Two-stage matroid selection, Distributional ambiguity, Conditional value-at-risk, Approximation algorithms.\par}
\end{abstract}
\endgroup

\section{Introduction}
\label{sec:introduction}

Selecting a maximum-weight independent set in a matroid is a fundamental problem in combinatorial optimization \citep{edmonds1971matroids,oxley2011matroid}. In the classical formulation, all weights are known when the set is chosen. A two-stage stochastic formulation distinguishes decisions made before uncertainty is resolved from those that can adapt to the realized data \citep[Chapter~2]{shapiro2021lectures}. When the two stages share a matroid constraint, choosing an element early secures a known reward but may limit what can be added later.

We study this tradeoff in a two-stage stochastic independent-set model under a matroid constraint \citep{li2022submodularity}. Let $\mathcal M=(V,\mathcal I)$ be the matroid of feasible selections on $V=\{1,\ldots,n\}$. Before observing the vector $b=(b_1,\ldots,b_n)\in\mathbb R^n$ of future rewards, the decision maker irrevocably selects $S\in\mathcal I$ and earns $a(S):=\sum_{i\in S}a_i$, where $a_i\in\mathbb R$. Once $b$ is revealed, the decision maker may add $T\subseteq V\setminus S$ and earn $\sum_{i\in T}b_i$, provided $S\cup T\in\mathcal I$. The best additional reward for a fixed $S$ is therefore
	\begin{equation}
		Q(S,b):=\max\left\{\sum_{i\in T}b_i:\ T\subseteq V\setminus S,\ S\cup T\in\mathcal I\right\}.
		\label{eq:Q-classical}
	\end{equation}
For a compactly supported joint distribution $P$ of $b$, the resulting nominal problem is
	\begin{equation}
		\max_{S\in\mathcal I}\left\{a(S)+\mathbb E_P[Q(S,b)]\right\}.
		\label{eq:SHP}
	\end{equation}
We refer to this problem as two-stage stochastic matroid selection (TSMS).
The following applications illustrate the common structure in~\eqref{eq:SHP}.

\paragraph{Job acceptance with deferred assignment}
A service provider accepts jobs in two batches using a fixed pool of qualified workers, each able to perform at most one job. Acceptance is irrevocable, but assignment is deferred, and rewards depend on jobs rather than assignments. Let $V=V_0\dot\cup V_1$, where $V_0$ and $V_1$ are the current and future job sets, and let $\mathcal I$ consist of job sets assignable to distinct qualified workers. Accepting $S\subseteq V_0$ earns the known reward $a(S)$; after all future-job rewards are observed, accepting $T\subseteq V_1$ earns $b(T)$, subject to $S\cup T\in\mathcal I$. Thus $Q(S,b)$ is the best additional reward compatible with serving $S$. Equation~\eqref{eq:SHP} represents this setting by taking $a_i=0$ on $V_1$ and $b_i=0$ on $V_0$; zero-reward choices in an unavailable stage can be deleted without loss. These feasible sets form a transversal matroid; additional matroid constraints on worker use give a Rado-induced matroid \citep[Definition~2.4]{garg2021rado}. This is a two-stage abstraction of deferred assignment in flexible service and product allocation \citep{akcay2010dynamic,gallego2004flexible}.

\paragraph{Selecting network links without cycles.}
Consider a graph $G=(N,E)$ whose links can be selected now for known rewards or later for uncertain rewards, with the combined selection required to be cycle-free. Take $V=E$ and $\mathcal I=\{A\subseteq E:A\text{ is acyclic}\}$, the graphic matroid. Selecting $S$ now earns $a(S)$; after all future rewards are observed, additional links $T\subseteq E\setminus S$ earn $b(T)$, subject to $S\cup T\in\mathcal I$. Thus $Q(S,b)$ is the maximum additional reward from an acyclic completion of $S$. This gives the two-stage maximum-weight forest version of~\eqref{eq:SHP}, related to two-stage graph optimization \citep{escoffier2010two,letournel2011tdi}.

\paragraph{Deciding when to sell assets.}
An owner has $n$ indivisible assets and may sell at most $k$ of them across two dates. Selling asset $i$ now earns the known price $a_i$; holding it preserves the option to sell later at the random price $b_i$, once all future prices are observed. Here $S$ consists of assets sold now, $T$ of unsold assets sold later, and $|S|+|T|\le k$.
Thus~\eqref{eq:SHP} gives an optional-sale version of the Sell-or-Hold Problem (SHP) of \citet{he2012sell}, with the total-sales limit represented by $U_{k,n}$. For nonnegative prices, its optimal value agrees with the original exactly-$k$ formulation.

The nominal formulation~\eqref{eq:SHP} requires specifying the joint distribution of future rewards. In practice, dependence is difficult to estimate, and finite samples leave uncertainty about the marginal distributions as well. Treating empirical marginals as exact can therefore overlook a source of model error. We account for uncertainty in both the marginals and the dependence structure and ask when we can explicitly construct a single distribution that is worst for every feasible first-stage decision.
We represent this uncertainty by a nonempty ambiguity set $\mathcal A$ of joint distributions for $b$. Let $\Xi=\prod_i\Xi_i$, with each $\Xi_i\subset\mathbb R$ compact, and denote the set of Borel probability measures on $\Xi$ by $\mathcal P(\Xi)$. Given $\mathcal A\subseteq\mathcal P(\Xi)$, the distributionally robust TSMS problem (DR-TSMS) is
\begin{equation}\label{eq:CR-SHP}
\max_{S\in\mathcal I}\left\{a(S)+\inf_{P\in\mathcal A}\mathbb E_P[Q(S,b)]\right\}.
\end{equation}
Section~\ref{sec:CRSHP} gives conditions under which this problem reduces exactly to TSMS under a fixed joint distribution.

The worst-case expectation in~\eqref{eq:CR-SHP} protects average reward against distributional ambiguity but does not specifically target low-reward outcomes. For a given distribution, lower-tail conditional value-at-risk (CVaR) measures the average reward in the worst $\alpha$ fraction of outcomes. Taking the worst value of this tail measure over $\mathcal A$ gives robust CVaR. We also study a weighted combination of nominal expected reward and robust CVaR to balance average performance under a reference distribution against downside protection.

\subsection{Related work}

\paragraph{Two-stage selection and approximation}
Scenario aggregation can simplify two-stage stochastic programs with fixed recourse \citep{song2015adaptive}. In two-stage selection, the benefit of having few scenarios depends on the feasible family. For matching and spanning trees, the approximation guarantees of \citet{escoffier2010two} improve with fewer scenarios. For a stage-partitioned forest model, a two-scenario formulation is integral \citep{letournel2011tdi}. Under a cardinality constraint, the Sell-or-Hold Problem is solvable in polynomial time for any fixed scenario count but is NP-hard when the count is part of the input \citep{he2012sell}. Restricting the number of values per asset gives a separate tractability boundary \citep{du2015discrete}. Related approximation problems with matroid constraints include robust covering and stochastic probing \citep{gupta2015robust,gupta2016probing}. For general matroids, we build on the mean-based rule of \citet{escoffier2010two} to obtain guarantees that account for matroid structure and scenario contributions. Our complexity results contrast the limits of approximation for general matroids with a deterministic EPTAS under cardinality constraints.

\paragraph{Submodularity and worst-case dependence}
Fixed marginals allow dependence to be treated as the uncertain input. This viewpoint yields tractable bounds on expected optimal values for structured linear and discrete problems \citep{chen2022distributionally}. In two-stage models, structure in the recourse function can also reveal the worst distribution itself. With supermodular recourse costs and suitable moment information, \citet{long2024supermodularity} construct decision-independent worst distributions from chains of scenarios.

Under a given joint law, \citet{li2022submodularity} show that the two-stage objective is submodular in the first-stage set $S$ under matroid constraints. For distributional optimization, we instead fix $S$ and need submodularity of $Q(S,b)$ in the future values $b$. This follows from the known submodularity of weighted matroid rank in its weights \citep[Observation~12]{patton2023submodular}, applied to the contraction by $S$. The classical fixed-marginal result then gives the comonotonic coupling as a worst distribution \citep{bach2019submodular}. We use this connection to characterize which independence systems admit a common worst comonotonic law for each collection of candidate marginals.

\paragraph{Ambiguity in marginal distributions}
When marginals are estimated rather than known, ambiguity sets can be built from statistical tests or distances to an empirical joint law \citep{bertsimas2018robust,bertsimas2022sample}. Distance constraints can also be imposed separately on the marginals and the copula \citep{fan2024marginal}. We ask when a prescribed comonotonic law remains worst as the admissible marginals vary. On finite product spaces, we characterize this property for the full class of nondecreasing submodular objectives. The condition depends on stochastic dominance and on whether the candidate coupling is admissible. Marginal CDF bands and marginal type-$\infty$ Wasserstein balls show how it can be met without fixing the marginals.

\paragraph{Lower-tail risk}
The optimization representation of CVaR makes it possible to optimize tail risk directly \citep{rockafellar2000optimization}. Worst-case CVaR extends this idea to an uncertain distribution \citep{zhu2009worst}. For TSMS, we ask whether adding tail protection requires a different worst distribution or a change in the structure of the selection problem. The same comonotonic law remains worst across first-stage decisions and tail levels under our ambiguity condition. With finite marginal supports, its ordered scenarios can then be reweighted independently of the first-stage decision, turning the tail criterion into an expectation without changing the feasible sets.

\subsection{Challenges and Contributions}

The computational difficulty lies both in evaluating decisions under ambiguity and in choosing the best one. Evaluating a single decision can be costly even when the marginals are fixed. With only three support points per marginal, there are already $3^n$ possible joint scenarios. The worst-case distribution for one decision need not be worst for another, so this calculation may have to be repeated. A common worst-case distribution lets us evaluate all decisions under the same law, but finding the best first-stage set under that law can still be NP-hard. Our main contributions are as follows.

\setlength{\emergencystretch}{1em}

\paragraph{1. Characterizations of a common worst coupling}
Among independence systems, matroids are exactly those for which the comonotonic coupling of any finitely supported candidate marginals on $\mathbb R_+$ minimizes expected recourse for all feasible first-stage decisions over the corresponding stochastic-dominance envelope. The same equivalence holds for lower-tail CVaR at any fixed tail level. Separately, on a finite product space, a prescribed comonotonic law minimizes the expectation of every nondecreasing submodular objective over a closed ambiguity set if and only if it belongs to the set and its marginals are stochastically least among those of the admissible laws. The necessity in this second result is for the full class of objectives, not for TSMS recourse alone.

\paragraph{2. Exact reformulations for expectation and tail risk}
For matroid recourse, our ambiguity condition yields the same worst law for expectation and lower-tail CVaR at every tail level. Fixed marginals, marginal CDF bands, and marginal type-$\infty$ Wasserstein balls satisfy this condition with explicit least marginals. If the least marginals have finite support sizes $m_i^*$, their comonotonic coupling has at most $\sum_i m_i^*-n+1$ ordered scenarios. This ordering lets us express robust CVaR as an expectation by reweighting the scenarios independently of the first-stage decision. The reformulations for robust expectation, robust CVaR, and the mixed objective preserve the matroid and the value of each feasible first-stage decision.

\paragraph{3. Approximation guarantees and their limits}
Our three-candidate algorithm for general matroids guarantees
\[
\max\left\{\gamma(\mathcal M),\frac{D(\mathcal M)}{2D(\mathcal M)-1},\frac1{2-\sigma_2}\right\},
\]
where $\gamma(\mathcal M)$ is the rank density, $D(\mathcal M)$ is the maximum cocircuit size, and $\sigma_2$ is the share of the wait-all value from the two largest scenario contributions. For $U_{k,n}$, the rank-density term recovers the $k/n$ term in the guarantee of \citet{he2012sell}. Exact polynomial-time optimization is possible with at most two scenarios, but three already rule out a deterministic PTAS unless $P=NP$. When the scenario count is part of the input, the same complexity assumption rules out any deterministic polynomial-time ratio above $4/5$. For cardinality constraints, we obtain a deterministic EPTAS in $2^{O(\varepsilon^{-2})}\operatorname{poly}(\text{input size})$ time, whereas a deterministic FPTAS would imply $P=NP$. A chain embedding transfers the hardness bounds to fixed-marginal robust expectation and, at any fixed rational tail level, to fixed-marginal robust CVaR.

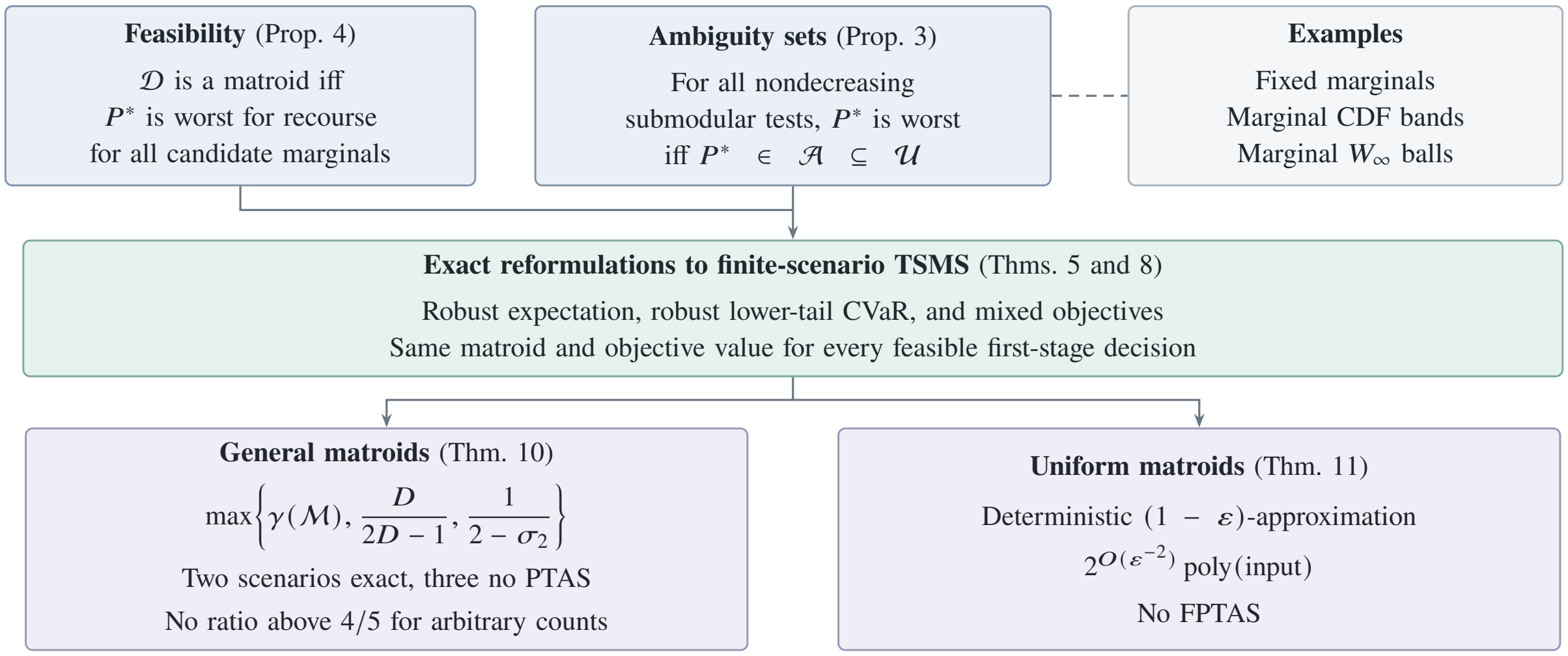
\begin{figure}[!t]
\centering
\definecolor{roadmapInk}{HTML}{20272C}
\definecolor{roadmapLine}{HTML}{687781}
\definecolor{roadmapStructureFill}{HTML}{EAF0F6}
\definecolor{roadmapStructureEdge}{HTML}{8195A8}
\definecolor{roadmapModelFill}{HTML}{F4F6F8}
\definecolor{roadmapModelEdge}{HTML}{A8B2BA}
\definecolor{roadmapReductionFill}{HTML}{E5F2EE}
\definecolor{roadmapReductionEdge}{HTML}{7EAAA0}
\definecolor{roadmapAlgorithmFill}{HTML}{F0EDF7}
\definecolor{roadmapAlgorithmEdge}{HTML}{A196B5}
\begin{tikzpicture}[
  x=\textwidth,y=1cm,
  every node/.style={font=\fontsize{8}{10.5}\selectfont,align=center,text=roadmapInk},
  panel/.style={draw=roadmapModelEdge,fill=roadmapModelFill,line width=.55pt,rounded corners=2pt,inner sep=4pt},
  structure panel/.style={panel,draw=roadmapStructureEdge,fill=roadmapStructureFill},
  reduction panel/.style={panel,draw=roadmapReductionEdge,fill=roadmapReductionFill},
  algorithm panel/.style={panel,draw=roadmapAlgorithmEdge,fill=roadmapAlgorithmFill},
  top panel/.style={anchor=north,minimum height=1.82cm},
  link/.style={draw=roadmapLine,line width=.6pt,-{Stealth[length=4pt,width=3pt]}},
  branch/.style={draw=roadmapLine,line width=.6pt},
  example link/.style={branch,densely dashed}
]
\node[structure panel,top panel,text width=.272\textwidth] (feasibility) at (.16,0) {
  \textbf{Feasibility}~(Prop.~\ref{prop:matroid_characterization})\\[3pt]
  $\mathcal D$ is a matroid iff\\
  $P^*$ is worst for recourse\\
  for all candidate marginals
};
\node[structure panel,top panel,text width=.30\textwidth] (ambiguity) at (.5,0) {
  \textbf{Ambiguity sets}~(Prop.~\ref{prop:universal_ambiguity})\\[3pt]
  For all nondecreasing\\
  submodular tests, $P^*$ is worst\\
  iff $P^*\in\mathcal A\subseteq\mathcal U$
};
\node[panel,top panel,text width=.25\textwidth] (examples) at (.84,0) {
  \textbf{Examples}\\[3pt]
  Fixed marginals\\
  Marginal CDF bands\\
  Marginal $W_\infty$ balls
};
\draw[example link] (ambiguity.east) -- (examples.west);

\path (ambiguity.south) ++(0,-.24) coordinate (merge) ++(0,-.30) coordinate (reduction top);
\node[reduction panel,anchor=north,text width=.93\textwidth] (tsms) at (reduction top) {
  \textbf{Exact reformulations to finite-scenario TSMS}~(Thms.~\ref{prop:CR2C} and~\ref{thm:final_reformulation})\\[3pt]
  Robust expectation, robust lower-tail CVaR, and mixed objectives\\
  Same matroid and objective value for every feasible first-stage decision
};
\draw[branch] (ambiguity.south) -- (merge);
\draw[branch] (feasibility.south) |- (merge);
\draw[link] (merge) -- (tsms.north);

\path (tsms.south) ++(0,-.23) coordinate (split);
\path (split) ++(-.25,-.28) coordinate (general top)
      (split) ++(.25,-.28) coordinate (uniform top);
\node[algorithm panel,anchor=north,text width=.427\textwidth,minimum height=2.25cm] (general) at (general top) {
  \textbf{General matroids}~(Thm.~\ref{thm:matroid_combined})\\[4pt]
  $\displaystyle\max\!\left\{\gamma(\mathcal M),\frac{D}{2D-1},\frac1{2-\sigma_2}\right\}$\\[4pt]
  Two scenarios exact, three no PTAS\\[2pt]
  No ratio above $4/5$ for arbitrary counts
};
\node[algorithm panel,anchor=north,text width=.427\textwidth,minimum height=2.25cm] (uniform) at (uniform top) {
  \textbf{Uniform matroids}~(Thm.~\ref{thm:cardinality_eptas})\\[4pt]
  Deterministic $(1-\varepsilon)$-approximation\\[3pt]
  $2^{O(\varepsilon^{-2})}\operatorname{poly}(\text{input})$\\[3pt]
  No FPTAS
};
\draw[branch] (tsms.south) -- (split);
\draw[link] (split) -| (general.north);
\draw[link] (split) -| (uniform.north);
\end{tikzpicture}
\caption{Roadmap of the theoretical results.}
\label{fig:matroid_roadmap}
\end{figure}

Numerical experiments with laminar constraints assess solution quality and computational efficiency, then examine how dependence ambiguity and risk preferences affect out-of-sample performance. Controlled tests keep the marginals fixed while changing dependence, and mixed objectives illustrate the tradeoff between mean performance and lower-tail protection. A stylized price-portfolio study using PJM data provides a complementary empirical illustration.
Figure~\ref{fig:matroid_roadmap} summarizes the overall theoretical contributions discussed above.

\FloatBarrier

The remainder of the paper is organized as follows. Section~\ref{sec:CRSHP} develops the structural characterization and expectation-based reformulations. Section~\ref{sec:CVAR} treats robust CVaR and mixed objectives. Section~\ref{sec:approximation_algorithms} presents the approximation guarantees and complexity boundaries. Section~\ref{sec:numerical_experiments} reports the numerical experiments, and Section~\ref{sec:conclusion} concludes.

\section{Ambiguity Sets and Matroid Recourse}
\label{sec:CRSHP}

The worst distribution in~\eqref{eq:CR-SHP} may depend on the first-stage decision, so evaluating a single decision does not by itself remove the distributional optimization. We seek one distribution that is worst for every feasible decision, allowing the robust model to become a stochastic selection problem under a fixed law. In this section, we study the feasibility structures and distributional information to permit such a reformulation.

\subsection{Recourse structure and the role of matroids}

The reformulation uses the submodularity of the recourse function $Q(S,b)$ in the value vector $b$ for each fixed $S\in\mathcal I$. We first recall the definition on a domain closed under componentwise maximum and minimum, as is the product space $\Xi=\prod_i\Xi_i$.

	\begin{definition}[Submodular Function, \citep{lorentz1953inequality,topkis1978minimizing}]
A function $ f: \Xi \to \mathbb{R} $ is said to be \emph{submodular} if for all $ x, y \in \Xi $, the following inequality holds:
		\begin{equation}\label{eq:submodular}
			f(x) + f(y) \ge f(x \lor y) + f(x \land y),
		\end{equation}
		where $ \lor $ denotes the entry-wise maximum and $ \land $ denotes the entry-wise minimum between $x$ and $y$.
	\end{definition}

An \emph{independence system} is a pair $(V,\mathcal D)$, where $V$ is finite and $\mathcal D\subseteq2^V$ is nonempty and \emph{downward closed}: $A\subseteq B\in\mathcal D$ implies $A\in\mathcal D$. It is a matroid if it also satisfies augmentation: if $A,B\in\mathcal D$ and $|A|<|B|$, then $A\cup\{e\}\in\mathcal D$ for some $e\in B\setminus A$ \citep{oxley2011matroid}.

	For a matroid $\mathcal M=(V,\mathcal I)$, its rank function is defined as
	\[
	r_{\mathcal M}(A):=\max\{|J|:J\subseteq A,\ J\in\mathcal I\},\qquad A\subseteq V.
	\]
	It is nondecreasing and satisfies
	\[
	r_{\mathcal M}(A)+r_{\mathcal M}(B)
	\ge r_{\mathcal M}(A\cup B)+r_{\mathcal M}(A\cap B),\qquad A,B\subseteq V.
	\]
	For $S\in\mathcal I$, the contraction $\mathcal M/S$ is the matroid on $V\setminus S$ \citep{oxley2011matroid}, with
	\[
	\begin{aligned}
	\mathcal I(\mathcal M/S)&=\{T\subseteq V\setminus S:S\cup T\in\mathcal I\},\\
	r_{\mathcal M/S}(A)&=r_{\mathcal M}(A\cup S)-|S|,\qquad A\subseteq V\setminus S.
	\end{aligned}
	\]
	The next proposition follows from the weighted matroid-rank submodularity in \citet[Observation~12]{patton2023submodular}, applied to the contraction $\mathcal M/S$. For completeness, Appendix~\ref{app:proof_submodular} gives a short rank-integral verification.

		\begin{proposition}\label{prop:submodular}
		For every fixed $S\in\mathcal I$, the recourse function $Q(S,\cdot)$ is coordinatewise nondecreasing and submodular on $\mathbb R^n$.
	\end{proposition}
	We next ask which distributional information turns this recourse structure into a common worst distribution.

\subsection{Common worst distributions and structural characterization}

 For prescribed marginals $P_i$ on compact $\Xi_i$, write
\begin{equation}\label{eq:ambiguity_set}
\mathcal F(P_1,\ldots,P_n)
:=\{P\in\mathcal P(\Xi):P\text{ has marginal }P_i\text{ on coordinate }i\}.
\end{equation}
Their \emph{comonotonic coupling} evaluates all marginal quantiles at the same uniform level. We retain the reversed-quantile convention
\begin{equation}\label{eq:inverse_cumulative_func}
F_{P_i}(z)=P_i([z,\infty)),\qquad
F_{P_i}^{-1}(t)=\sup\{z\in\Xi_i:F_{P_i}(z)\ge t\},\quad 0<t\le1.
\end{equation}
The distribution of $(F_{P_1}^{-1}(U),\ldots,F_{P_n}^{-1}(U))$, for uniform $U$, is denoted by $P^\uparrow$. The classical extremal principle \citep[Proposition~4]{bach2019submodular} states that every continuous submodular $f$ satisfies
\begin{equation}\label{eq:inf_submodular}
\min_{P\in\mathcal F(P_1,\ldots,P_n)}\mathbb E_P[f]
=\mathbb E_{P^\uparrow}[f].
\end{equation}
We now combine this principle with stochastic dominance to allow marginal uncertainty.

We write $P_i^*\le_{\rm st}P_i$ when, at every reward threshold, the probability of exceeding it is no greater under $P_i^*$ than under $P_i$ (first-order stochastic dominance). Equivalently, their ordinary nondecreasing quantiles satisfy $q_i^*(u)\le q_i(u)$ for $0<u<1$. On a compact product space $\Xi$, define
\begin{equation}\label{eq:dominance_envelope}
\mathcal U(P_1^*,\ldots,P_n^*)
:=\{P\in\mathcal P(\Xi):P_i^*\le_{\rm st}P_i\text{ for every }i\}.
\end{equation}
The following proposition identifies exactly when a prescribed comonotonic law minimizes every nondecreasing submodular objective. This universal requirement is stronger than testing only $Q(S,\cdot)$.

\begin{proposition}\label{prop:universal_ambiguity}
Let $\Xi=\prod_i\Xi_i$ with finite nonempty $\Xi_i\subset\mathbb R$. Fix marginals $P_i^*$ supported on $\Xi_i$ and their comonotonic coupling $P^*$, and let $\mathcal A\subseteq\mathcal P(\Xi)$ be nonempty and closed. The identity
\[
\inf_{P\in\mathcal A}\mathbb E_P[f]=\mathbb E_{P^*}[f]
\]
holds for every coordinatewise nondecreasing real-valued submodular $f$ if and only if
$P^*\in\mathcal A\subseteq\mathcal U(P_1^*,\ldots,P_n^*)$.
\end{proposition}

See Appendix~\ref{app:proof_universal_ambiguity} for the proof.
Dropping monotonicity of $f$ in Proposition~\ref{prop:universal_ambiguity} replaces its condition by $P^*\in\mathcal A\subseteq\mathcal F(P_1^*,\ldots,P_n^*)$, since testing both $h(b_i)$ and $-h(b_i)$ forces the marginals to equal $P_i^*$. For TSMS, since $Q(S,\cdot)$ is nondecreasing, we adopt the following assumption.
\begin{assumption}\label{ass:common_worst}
There exist marginal laws $P_i^*$ on $\Xi_i$ whose comonotonic coupling $P^*$ satisfies
\begin{equation}\label{eq:common_worst_condition}
P^*\in\mathcal A\subseteq\mathcal U(P_1^*,\ldots,P_n^*).
\end{equation}
\end{assumption}
The quantile proof extends this sufficient condition to continuous nondecreasing submodular functions on compact product spaces.

We next characterize the independence systems with this property for all candidate marginals. {Let $(V,\mathcal D)$ be an independence system on a finite ground set, and define}
\[
Q_{\mathcal D}(S,b):=\max\left\{\sum_{i\in T}b_i:T\subseteq V\setminus S,\ S\cup T\in\mathcal D\right\},\qquad S\in\mathcal D.
\]
\begin{proposition}\label{prop:matroid_characterization}
The following statements are equivalent:
\begin{enumerate}
\item[(i)] $(V,\mathcal D)$ is a matroid.
\item[(ii)] For every compact product $\Xi=\prod_i\Xi_i\subseteq\mathbb R_+^n$ and every collection of finitely supported candidate marginals $P_i^*$ on $\Xi_i$, their comonotonic coupling $P^*$ minimizes $\mathbb E_P[Q_{\mathcal D}(\varnothing,b)]$ over $P\in\mathcal U(P_1^*,\ldots,P_n^*)$.
\item[(iii)] For every such product space and candidate marginal collection, $P^*$ simultaneously minimizes $\mathbb E_P[Q_{\mathcal D}(S,b)]$ over the same envelope for all $S\in\mathcal D$.
\end{enumerate}
\end{proposition}
The proof uses Proposition~\ref{prop:submodular} and the quantile comparison for sufficiency, and fixed-marginal two-point laws for necessity; see Appendix~\ref{app:proof_matroid_characterization}.

For matroid recourse, {Assumption~\ref{ass:common_worst}} yields the following pointwise reformulation.
\begin{theorem}\label{prop:CR2C}
Suppose {Assumption~\ref{ass:common_worst}} holds on compact $\Xi$. For every $S\in\mathcal I$,
\begin{equation}\label{eq:CR-SHP_reformulation}
\min_{P\in\mathcal A}\mathbb E_P[Q(S,b)]
=\mathbb E_{P^*}[Q(S,b)].
\end{equation}
If each $P_i^*$ has $m_i^*$ support points, then $P^*$ has at most $\sum_i m_i^*-n+1$ componentwise ordered scenarios. Hence~\eqref{eq:CR-SHP} is a finite-scenario TSMS on the same matroid, preserving every feasible first-stage objective value.
\end{theorem}
See Appendix~\ref{app:proof_crshp_reformulation} for the proof. The inverse-quantile construction \citep{bach2019submodular} merges the interior reversed cumulative breakpoints of the least marginals with 0 and 1 into $0=t_0<\cdots<t_m=1$, and sets
\begin{equation}\label{eq:comonotonic_scenarios}
b^{(j)}=\bigl(F_{P_1^*}^{-1}(t_j),\ldots,F_{P_n^*}^{-1}(t_j)\bigr),
\qquad w^{(j)}=t_j-t_{j-1}.
\end{equation}
Then $P^*=\sum_jw^{(j)}\delta_{b^{(j)}}$ and $b^{(1)}\ge\cdots\ge b^{(m)}$. With $M^*=\sum_i m_i^*$, explicit construction costs $O(M^*\log M^*+nm)$ unit-cost arithmetic operations, excluding the cost of obtaining the least marginals.

We now give three representative ambiguity-set specifications satisfying Assumption~\ref{ass:common_worst}. All leave dependence unrestricted and take the form
\begin{equation}\label{eq:rectangular_marginals}
\mathcal A_0=\{P:P_i\in\mathcal A_i,\ i\in V\}.
\end{equation}
If each $\mathcal A_i$ contains a stochastically least law $P_i^*$, their comonotonic coupling belongs to $\mathcal A_0$, so Assumption~\ref{ass:common_worst} holds.

\paragraph{(i) Fixed marginals}
Set $\mathcal A_i=\{P_i\}$, so $\mathcal A_0=\mathcal F(P_1,\ldots,P_n)$ and $P_i^*=P_i$. {Fixed marginals with unrestricted dependence give the correlation-robust special case studied in marginal-based robust optimization \citep{chen2022distributionally}.}

\paragraph{(ii) Marginal CDF bands}
Let $\widehat P_i$ be supported on a known interval $[\ell_i,u_i]$, and write $G_i(z)=P_i(({-\infty},z])$ for the ordinary CDF, distinct from the reversed function in~\eqref{eq:inverse_cumulative_func}. For $0\le\eta_i\le1$, a Kolmogorov--Smirnov band is
\begin{equation}\label{eq:cdf_band}
\mathcal A_i^{\rm KS}
=\{P_i:\operatorname{supp}(P_i)\subseteq[\ell_i,u_i],\quad
\sup_z|G_i(z)-\widehat G_i(z)|\le\eta_i\}.
\end{equation}
These bands bound errors in threshold probabilities and connect goodness-of-fit testing to DRO \citep{bertsimas2018robust}. The least marginal has the largest admissible CDF:
\begin{equation}\label{eq:cdf_least}
G_i^*(z)=\begin{cases}
0,&z<\ell_i,\\
\min\{1,\widehat G_i(z)+\eta_i\},&\ell_i\le z<u_i,\\
1,&z\ge u_i.
\end{cases}
\end{equation}
This is a CDF on $[\ell_i,u_i]$, with
\[
0\le G_i^*(z)-\widehat G_i(z)
=\min\{\eta_i,1-\widehat G_i(z)\}\le\eta_i
\]
for $\ell_i\le z<u_i$, while the CDFs agree outside this interval; hence $P_i^*\in\mathcal A_i^{\rm KS}$. Every admissible CDF satisfies $G_i\le G_i^*$, so $P_i^*\le_{\rm st}P_i$. For $N_i$ empirical observations the support has at most $N_i+1$ points. A confidence interpretation requires justified support bounds and simultaneous marginal calibration under the sampling model; iid calibration need not apply to temporally dependent data.

\paragraph{(iii) Marginal type-$\infty$ Wasserstein balls}
Type-$\infty$ Wasserstein balls bound the displacement from a reference distribution. Applications include two-stage sample robust optimization and residuals-based distributionally robust optimization with covariates \citep{bertsimas2022sample,kannan2024residuals}. Here, for $r_i\ge0$, we impose the bound separately on each marginal:
\begin{equation}\label{eq:marginal_winf}
\mathcal A_i^\infty
=\{P_i:\operatorname{supp}(P_i)\subseteq[\ell_i,u_i],\quad
W_\infty(P_i,\widehat P_i)\le r_i\}.
\end{equation}
In one dimension $W_\infty$ is the essential supremum of quantile differences. Thus
\begin{equation}\label{eq:winf_least}
q_i^*(v)=\max\{\ell_i,\widehat q_i(v)-r_i\},\qquad 0<v<1,
\end{equation}
is a nondecreasing quantile taking values in $[\ell_i,u_i]$ and satisfying $0\le\widehat q_i(v)-q_i^*(v)\le r_i$, so $P_i^*\in\mathcal A_i^\infty$. Conversely, the support and quantile-distance bounds give
\[
q_i(v)\ge\max\{\ell_i,\widehat q_i(v)-r_i\}
=q_i^*(v)\quad\text{for almost every }v,
\]
for every admissible marginal, proving $P_i^*\le_{\rm st}P_i$. For $N_i$ empirical observations, shift the values downward by $r_i$, truncate at $\ell_i$, and merge repeats, giving at most $N_i$ support points. Statistical guarantees for joint balls do not automatically extend to these marginal balls.

Thus all three specifications satisfy Assumption~\ref{ass:common_worst} through~\eqref{eq:rectangular_marginals}.

\begin{remark}\label{rem:joint_information}
Assumption~\ref{ass:common_worst} also permits joint restrictions. For a nominal joint law $\widehat P$, let
\[
\mathcal A_r=\mathcal A_0\cap\{P:W_1(P,\widehat P)\le r\}.
\]
If $r\ge W_1(P^*,\widehat P)$, then $P^*\in\mathcal A_r\subseteq\mathcal A_0$, so Assumption~\ref{ass:common_worst} holds and the worst value is unchanged. For explicit finite laws the threshold is a transport LP. Smaller radii exclude $P^*$ and are not covered by this argument. Related joint and copula distance restrictions appear in \citet{fan2024marginal}.
\end{remark}

\section{Lower-Tail Risk and Mixed Objectives}\label{sec:CVAR}

Under Assumption~\ref{ass:common_worst}, we show that $P^*$ also minimizes lower-tail CVaR for every feasible first-stage decision. When the least marginals are finitely supported, the scenario order yields a decision-independent expectation representation.
For a tail probability $\alpha\in(0,1]$, the lower-tail CVaR is defined as
\begin{equation}\label{eq:CVaR_def}
\mathrm{CVaR}_{\alpha,P}(Q(S,b))
:={\max_{\eta\in\mathbb R}}
\left\{\eta-\frac1\alpha\mathbb E_P[(\eta-Q(S,b))^+]\right\},
\end{equation}
where $(x)^+=\max\{x,0\}$. This is the average profit in the worst $\alpha$-fraction of outcomes, with fractional mass at a boundary atom when needed. At $\alpha=1$, it equals $\mathbb E_P[Q(S,b)]$.
{For a given nominal law this criterion defines CVaR-TSMS; minimizing over $\mathcal A$ gives DR-CVaR-TSMS:}
\begin{equation}\label{eq:CC-SHP}
\max_{S\in\mathcal I}
\left\{a(S)+\min_{P\in{\mathcal A}}
\mathrm{CVaR}_{\alpha,P}(Q(S,b))\right\}.
\end{equation}

{Suppose first that the least marginals are finitely supported, and write their comonotonic coupling as $P^*=\sum_jw^{(j)}\delta_{b^{(j)}}$, with $b^{(1)}\ge\cdots\ge b^{(m)}$.} Monotonicity of $Q(S,\cdot)$ gives the same scenario order for the recourse profits of every $S$, so their lower tails admit a common reweighting.

\begin{definition}[Lower-tail distribution]\label{def:tail_dist}
For the ordered scenarios above, put
\[
\bar W_j:=\sum_{\ell=j}^m w^{(\ell)},\qquad
\bar W_{m+1}:=0,\qquad
j_\alpha:=\max\{j:\bar W_j\ge\alpha\}.
\]
Define $\widetilde P_\alpha$ by the probabilities
\[
\widetilde w_\alpha^{(j)}:=
\begin{cases}
0,&j<j_\alpha,\\
(\alpha-\bar W_{j_\alpha+1})/\alpha,&j=j_\alpha,\\
w^{(j)}/\alpha,&j>j_\alpha.
\end{cases}
\]
\end{definition}
The surrogate distribution $\widetilde P_\alpha$ is independent of $S$ but generally changes the {least} marginals; it need not belong to {$\mathcal A$}.

\begin{theorem}\label{thm:final_reformulation}
Under Assumption~\ref{ass:common_worst}, for every $S\in\mathcal I$ and $\alpha\in(0,1]$,
\begin{equation}\label{eq:cvar_objective_identity}
\min_{P\in\mathcal A}\mathrm{CVaR}_{\alpha,P}(Q(S,b))
=\mathrm{CVaR}_{\alpha,P^*}(Q(S,b)).
\end{equation}
For finite least marginals, problem \eqref{eq:CC-SHP} becomes
\begin{equation}\label{eq:final_SHP}
\max_{S\in\mathcal I}\{a(S)+\mathbb E_{\widetilde P_\alpha}[Q(S,b)]\}.
\end{equation}

\end{theorem}
See Appendix~\ref{app:proof_final_cvar_reformulation} for its proof.
The equivalence in Proposition~\ref{prop:matroid_characterization} also holds with expectations replaced by lower-tail CVaR at any fixed $\alpha\in(0,1]$, with the same universal quantifiers; see Appendix~\ref{app:proof_matroid_characterization_cvar}.

{The same reformulation permits a direct tradeoff between nominal expected reward and robust tail protection.} For $\lambda\in[0,1]$ and a prescribed compactly supported nominal distribution $P_0$, not necessarily in {$\mathcal A$}, consider the following Mixed TSMS model
\begin{equation}\label{eq:mixed_model}
\max_{S\in\mathcal I}
\left\{a(S)+(1-\lambda)\mathbb E_{P_0}[Q(S,b)]
+\lambda\min_{P\in{\mathcal A}}\mathrm{CVaR}_{\alpha,P}(Q(S,b))\right\}.
\end{equation}
For finitely supported least marginals, Theorem~\ref{thm:final_reformulation} and linearity of expectation give the pointwise-equivalent TSMS under $\overline P_\lambda=(1-\lambda)P_0+\lambda\widetilde P_\alpha$:
\begin{equation}\label{eq:mixed_model_single_dist}
\max_{S\in\mathcal I}
\{a(S)+\mathbb E_{\overline P_\lambda}[Q(S,b)]\}.
\end{equation}
The endpoints $\lambda=0,1$ recover nominal TSMS and DR-CVaR-TSMS, respectively. If $\lambda<1$, finite nominal support is needed to apply the finite-scenario algorithms to the mixture, but not for the expectation identity. With $m_0$ nominal support points, the mixture has at most $m_0+m$ scenarios.
This mixes nominal expectation with worst-case CVaR, rather than choosing one common adversarial law for their sum. The mixture need not have chain support; the algorithms below allow arbitrary explicitly listed scenarios.

\section{Reformulation-Based Approximation Algorithms}\label{sec:approximation_algorithms}

Under Assumption~\ref{ass:common_worst}, Sections~\ref{sec:CRSHP} and~\ref{sec:CVAR} give one computational pipeline: construct the least marginals and their comonotonic law, reweight for CVaR when needed, and combine with the nominal law for mixed objectives. When the laws used in the objective have finite support, the resulting problem has the form
\begin{equation}
			\label{eq:unified_shp}
			\max_{{S\in\mathcal I}}
			\left\{
			\sum_{i\in S} a_i
			+
			\mathbb{E}_{\bar P}\big[Q(S,b)\big]
			\right\}.
		\end{equation}
{Here $\bar P$ is the worst-case law, its tail proxy, or the appropriate mixture. We assume explicitly listed rational probabilities and values, and an independence oracle for $\mathcal M$. The bit complexity includes their complete encoding.}

\begin{lemma}\label{lem:nonnegative_reduction}
For each $i\in V$, set $a_i^+=\max\{a_i,0\}$ and $b_i^+=\max\{b_i,0\}$. Then
\[
\begin{aligned}
\max_{S\in\mathcal I}\left\{a(S)+\mathbb E_{\bar P}[Q(S,b)]\right\}=\max_{S\in\mathcal I}\left\{\sum_{i\in S}a_i^++\mathbb E_{\bar P}[Q(S,b^+)]\right\}.
\end{aligned}
\]
Moreover, for every $S\in\mathcal I$, the recovered set $S^0:=S\setminus\{i\in V:a_i<0\}$ belongs to $\mathcal I$ and satisfies
\[
\begin{aligned}
a(S^0)+\mathbb E_{\bar P}[Q(S^0,b)]\qquad\ge\sum_{i\in S}a_i^++\mathbb E_{\bar P}[Q(S,b^+)].
\end{aligned}
\]
\end{lemma}
The proof is in {Appendix~\ref{app:proof_nonnegative_reduction}}. {Henceforth we use nonnegative values, suppress $+$, and delete loops (elements in no independent set). Write $n=|V|$, $\bar P=\sum_jp_j\delta_{b^{(j)}}$, and $d^j=p_jb^{(j)}$.
}
\begin{equation}\label{eq:matroid_algorithm_objective}
\begin{aligned}
F(S)&:=a(S)+\sum_jQ(S,d^j),&\mathrm{OPT}&:=\max_{S\in\mathcal I}F(S),\\
W_j&:=Q(\varnothing,d^j),&W&:=\sum_jW_j.
\end{aligned}
\end{equation}
{Therefore, we discard zero-$W_j$ scenarios without rescaling the remaining $d^j$ and $m$ counts the remaining scenarios. We also assume $W>0$ since otherwise matroid greedy on $a$ is exact.}

\subsection{{An approximation algorithm for general matroids}}

We first propose an algorithm for general matroid constraint. Define
\begin{equation}\label{eq:matroid_mean_candidate}
\mu_i:=\sum_jd_i^j,\qquad v_i:=\max\{a_i,\mu_i\}.
\end{equation}
Algorithm~\ref{alg:matroid_candidates} compares three candidates under the full objective $F$: a mean-based candidate $S_G$, the wait-all decision $\varnothing$, and a candidate $S_J$ obtained by solving a subproblem with at most two scenarios.

\begin{algorithm}[htbp]
\caption{Three-candidate approximation for general matroids}
\label{alg:matroid_mean}\label{alg:matroid_candidates}
\begin{algorithmic}
\State \textbf{Input:} $\mathcal M$, nonnegative $a$, probability-weighted scenarios $d^1,\ldots,d^m$
\State Compute $\mu_i$ and $v_i$ from~\eqref{eq:matroid_mean_candidate}
\State Find a maximum-$v$ independent set $B_G$ by matroid greedy
\State Set $S_G\gets\{i\in B_G:a_i>\mu_i\}$
\State Compute the scenario contributions $W_j$
\State Let $J$ index the $\min\{2,m\}$ largest $W_j$
\State Solve~\eqref{eq:two_scenario_subproblem} by weighted matroid intersection, obtaining $S_J$
\State \textbf{return} $\widehat S\in\arg\max_{S\in\{S_G,\varnothing,S_J\}}F(S)$
\end{algorithmic}
\end{algorithm}

{
For the scenario set $J$ selected in Algorithm~\ref{alg:matroid_candidates}, the candidate $S_J$ solves
\begin{equation}\label{eq:two_scenario_subproblem}
H_J=\max_{S\in\mathcal I}\{a(S)+\sum_{j\in J}Q(S,d^j)\}.
\end{equation}
This subproblem is solvable in polynomial time by weighted matroid intersection on at most $3n$ elements; see Appendix~\ref{app:proof_matroid_algorithms} for the construction \citep{frank1981weighted}.}

{
To state the approximation guarantees, we introduce two matroid parameters. A nonempty set $C\subseteq V$ is a \emph{cocircuit} if it is inclusion-minimal among the sets whose deletion reduces the rank; equivalently,
\(
r_{\mathcal M}(V\setminus C)<r_{\mathcal M}(V)\) and \(
r_{\mathcal M}(V\setminus C')=r_{\mathcal M}(V) \)
for every \(C'\subsetneq C.
\)
Let $D(\mathcal M)$ denote the maximum cardinality of a cocircuit, and define
\[
\gamma(\mathcal M)=\min_{\varnothing\ne A\subseteq V}\frac{r_{\mathcal M}(A)}{|A|}.
\]
}

\begin{theorem}\label{thm:matroid_combined}
Assume that there exists an independence oracle for $\mathcal M$, the vectors $a,d^1,\ldots,d^m$ have nonnegative rational entries, and $W>0$.
\begin{enumerate}
\item[(a)] Set $\sigma_2=\sum_{j\in J}W_j/W$. Algorithm \ref{alg:matroid_candidates} runs in polynomial time and returns a solution $\widehat S$ satisfying
\begin{equation}
F(\widehat S)\ge\max\left\{\gamma(\mathcal M),\frac{D(\mathcal M)}{2D(\mathcal M)-1},\frac1{2-\sigma_2}\right\}\mathrm{OPT}.\label{eq:matroid_combined}
\end{equation}
\item[(b)] For $m\le2$, the problem is solvable exactly in polynomial time. For $m=3$, no deterministic PTAS exists unless $P=NP$, even for graphic matroids.
\item[(c)] When $m$ is part of the input, for every fixed $0<\eta<1/5$, no deterministic polynomial-time $(4/5+\eta)$-approximation exists unless $P=NP$, even for explicitly represented binary linear matroids.
\end{enumerate}
\end{theorem}

See Appendix~\ref{app:proof_matroid_combined} for the proof.
For the uniform matroid $U_{k,n}$, $\gamma(\mathcal M)=k/n$ and $D(\mathcal M)=n-k+1$. The guarantee~\eqref{eq:matroid_combined} therefore recovers the $k/n$ term of \citet{he2012sell}, while its scenario-dependent term strictly exceeds their $1/2$ term for finite $m$. For $m\ge2$, $\sigma_2\ge2/m$ also gives a scenario-count bound of $m/[2(m-1)]$, strictly above $m/(2m-1)$ from \citet{escoffier2010two}. Both bounds based on $m$ alone tend to $1/2$, and the best universal constant for arbitrary matroids remains open.

\subsection{A deterministic EPTAS for cardinality constraints}

{For cardinality constraints, we give a deterministic approximation scheme that achieves a $(1-\varepsilon)$-approximation for any $0<\varepsilon<1$.} Write $\operatorname{Top}_r(d_A)$ for the sum of the $r$ largest nonnegative coefficients in $A$, with $\operatorname{Top}_0=0$ and all coefficients used if $|A|<r$. Then
\[
F(S)=a(S)+\sum_j\operatorname{Top}_{k-|S|}(d^j_{V\setminus S}).
\]
The global LP relaxation, which optimizes rather than fixes the first-stage cardinality, is
\begin{equation}\label{eq:tsmscore-global-lp}
\begin{aligned}
L=\max_{x,y}\quad &a^\top x+\sum_j(d^j)^\top y^j\\
\text{s.t.}\quad &0\le x\le\mathbf1,\quad x(V)\le k,\\
&0\le y_i^j\le1-x_i,\quad y^j(V)\le k-x(V)\quad(i\in V,\ j\in[m]).
\end{aligned}
\end{equation}
Here $x(A)=\sum_{i\in A}x_i$. Let $\rho_j$ be the $(k+1)$st largest $d_i^j$ if $k<n$, and zero if $k=n$. {
Define the excess charges
\begin{equation}\label{eq:eptas_charges}
c_i=\sum_j(d_i^j-\rho_j)_+,\qquad
\sum_i c_i=W-k\sum_j\rho_j\le W.
\end{equation}
For $W>0$, set $\tau=\varepsilon^2W/50$ and call an element heavy if $c_i>\tau$. The charge budget bounds the number of heavy elements by $50/\varepsilon^2$. Algorithm~\ref{alg:cardinality_eptas} enumerates only the first-stage choices for these elements. In each branch it solves the LP with those choices fixed and rounds the remaining fractional first-stage coordinates deterministically. It then compares the rounded sets under the full objective $F$.

\begin{algorithm}[H]
\caption{{Deterministic EPTAS for $U_{k,n}$}}\label{alg:cardinality_eptas}
\begin{algorithmic}[1]
\State \textbf{Input:} $1\le k\le n$, rational $0<\varepsilon<1$, nonnegative $a,d^1,\ldots,d^m$
\State Compute $W$ and the charges~\eqref{eq:eptas_charges}; if $W=0$, return the $k$ largest-$a$ elements
\State Set $\tau\gets\varepsilon^2W/50$, $B\gets\{i:c_i>\tau\}$
\For{each $T\subseteq B$ with $|T|\le k$}
\State Solve~\eqref{eq:tsmscore-global-lp} with $x_i=1$ on $T$ and $x_i=0$ on $B\setminus T$, obtaining $x$
\State Round $x$ deterministically to a feasible $S_T$, keeping integral coordinates fixed
\State Record $S_T$ and its objective value $F(S_T)$
\EndFor
\State \textbf{return} a maximum-value recorded set, with fixed tie-breaking
\end{algorithmic}
\end{algorithm}

\begin{theorem}\label{thm:cardinality_eptas}
For explicitly listed nonnegative rational scenarios and $\mathcal M=U_{k,n}$, $1\le k\le n$:
\begin{enumerate}
\item[(a)] Algorithm~\ref{alg:cardinality_eptas} deterministically returns $F(S)\ge(1-\varepsilon)\mathrm{OPT}$ in time
\begin{equation}\label{eq:eptas_runtime}
2^{O(\varepsilon^{-2})}\operatorname{poly}(n,m,\mathcal B),
\end{equation}
where $\mathcal B$ includes the numerical input and rational accuracy.
\item[(b)] No deterministic FPTAS exists unless $P=NP$. This exclusion also holds for the fixed-marginal robust subclass and its robust CVaR version at any fixed rational $\alpha\in(0,1]$, allowing unrestricted price magnitudes.
\end{enumerate}
\end{theorem}
In the branch matching an optimal heavy-element choice, the LP value $L$ satisfies $\mathrm{OPT}\le L\le2\mathrm{OPT}$. The deterministic rounding loses at most $5\sqrt{\tau L}\le\varepsilon\mathrm{OPT}$ in this branch. The rounding procedure and the proof of~(a) are in Appendix~\ref{app:proof_eptas_scheme}; Appendix~\ref{app:proof_precision} proves~(b).

}

\section{Numerical Experiments}\label{sec:numerical_experiments}

The experiments address three questions: whether the reformulations permit reliable computation, how dependence ambiguity and risk preference affect out-of-sample revenues, and whether mixing nominal expectation with robust CVaR offers a useful compromise. Controlled synthetic tests isolate dependence effects and a historical PJM price case examines the models under portfolio concentration limits. {These experiments concern the fixed-marginal subclass and do not test the new marginal CDF bands or Wasserstein balls.}

\subsection{Experimental Setup}\label{subsec:synthetic_experiments}

The core study contains 400 laminar-matroid instances: 20 independent seeds, $n\in\{12,24\}$, three- or ten-point marginals, and five first-stage price levels:
\[
\begin{gathered}
\mu_i\sim U[50,100],\quad u_i\sim U[0.65,1.35],\quad a_i=\theta\mu_i u_i,\\
\theta\in\{0.60,0.85,1.05,1.25,1.45\}.
\end{gathered}
\]
The union of the two-stage selections obeys a total quota $n/2$, a quota $\lfloor n/3\rfloor$ in each half of the ground set, and a quota of three in each complete four-item block within a half. Independently permuting 120 observations from each marginal produces the nominal distribution $P_0$; its chain coupling has exactly the same marginals. Details appear in Appendix~\ref{app:test_distributions}.

{The five unmixed training configurations are nominal expectation (TSMS; table label N-E), robust expectation (DR-TSMS; DR-E), and robust CVaR (DR-CVaR-TSMS; DR-CV$_\alpha$) at $\alpha\in\{0.10,0.50,0.75\}$. The table prefix distinguishes a robust training policy from the CVaR evaluation metric. Mixed TSMS, labeled MIX$(\alpha,\lambda)$, weights nominal expectation by $1-\lambda$ and robust CVaR by $\lambda$ in~\eqref{eq:mixed_model}. Synthetic mixture tests fix $\alpha=0.75$ and use $\lambda\in\{0,0.25,0.50,0.75,1\}$; the endpoints are N-E and DR-CV$_{0.75}$. Nominal CVaR is not part of these five core configurations.}

Every policy is evaluated on the same 2,000 draws in each fixed-marginal test environment: independence, a Gaussian copula with correlation parameter $0.6$, and a $t_4$ copula with that parameter. All reported tail revenues use CVaR$_{0.10}$, regardless of training $\alpha$. We first average paired percentage changes within each seed's 20 parameter cells and then form approximate 95\% $t$ intervals across the 20 independent seed averages. The complete price and risk grids are retained, without selecting parameters by test performance.
For the out-of-sample model comparisons on small synthetic instances, we solve the complete mixed-integer reformulations with MATLAB's \texttt{intlinprog}. On larger instances, we take the better of $S_G$ and $\varnothing$ under the full training objective, following the basic rule of \citet{escoffier2010two}, and then improve it through feasible additions, deletions, and exchanges. See Appendix~\ref{app:local_improvement} for details. Neither the three-candidate rule nor the cardinality EPTAS is tested empirically. Synthetic timings use MATLAB R2026a on an Intel Core i5-13500H with 16 GB RAM; PJM policies use an independently cross-checked compiled Python implementation, whose timings are not pooled with the MATLAB results.

\subsection{{Computational Validation and Solution Quality}}

This subsection checks the numerical implementation of the reformulations and evaluates the quality and cost of the local-improvement procedure.
{As an implementation check, direct coupling LPs numerically reproduce the expectation and robust-CVaR reformulations on small instances with two- or three-point marginals.}

For the five unmixed configurations, Table~\ref{tab:mat_quality} evaluates the basic rule followed by model-specific local improvement at every reported size, including $n\le24$. Besides the 400 core instances, we use 60 larger instances with five new seeds, $n\in\{48,96\}$, both marginal types, and $\theta\in\{0.85,1.05,1.25\}$. Each instance--model pair counts as one solve, giving $20\times2\times5\times5=1{,}000$ solves per smaller size and $5\times2\times3\times5=150$ per larger size.

For each solve, $F(S)$ is the objective value of the set returned by the search. For $n\le24$, the benchmark $U$ is the upper bound from a separate mixed-integer run that solves the complete formulation to optimality within solver tolerance. For larger instances, $U$ is a numerically checked LP upper bound. We report the minimum $100F(S)/U$ and the mean search time, including the basic rule, local improvement, and final objective validation, but excluding scenario construction and benchmark computation. All ratios round to $100.000\%$, and no search cap is reached. The rounded ratios do not establish exact optimality.

\begin{table}[htbp]
\centering\small
\setlength{\tabcolsep}{4pt}
\caption{Solution quality and search time of the basic rule with local improvement. Each solve is one instance--model pair.}
\label{tab:mat_quality}
\begin{tabular*}{\TSMSresultstablewidth}{@{\extracolsep{\fill}\hspace{\tabcolsep}}llll}
\toprule
$n$ & Solves & Min. $F(S)/U$ (\%) & Search time (s) \\
\midrule
12 & 1000 & 100.000 & 0.02 \\
24 & 1000 & 100.000 & 0.08 \\
48 & 150 & 100.000 & 0.73 \\
96 & 150 & 100.000 & 13.33 \\
\bottomrule
\end{tabular*}
\end{table}

Table~\ref{tab:mat_scale} examines scalability when the chain support also grows. In the core experiments, all marginal probabilities are multiples of $1/120$, so the chain has at most 120 scenarios regardless of $n$. We therefore generate marginal probabilities separately without this common grid, using $n\in\{48,96,192\}$ and $L\in\{3,10\}$ support points per item. The laminar quotas follow Section~\ref{subsec:synthetic_experiments}, $\theta=1.05$, and each $(n,L)$ pair uses three seeds. Only DR-E results are reported here. The resulting chain sizes are $m=n(L-1)+1$; distribution-generation details are in Appendix~\ref{app:test_distributions}.

\begin{table}[htbp]
\centering\small
\setlength{\tabcolsep}{4pt}
\caption{{Scalability of chain construction and optimization for DR-E.}
{Times are means in seconds over three seeds; quality ratios are minima.}
}
\label{tab:mat_scale}
\begin{tabular*}{\TSMSresultstablewidth}{@{\extracolsep{\fill}\hspace{\tabcolsep}}rrrrrrr}
\toprule
$n$ & $L$ & $m$ & Chain time & Search time & LP time & Min. $F(S)/U$ (\%)\\
\midrule
48 & 3 & 97 & 0.005 & 1.54 & 0.12 & 100.000\\
48 & 10 & 433 & 0.016 & 6.24 & 0.97 & 100.000\\
96 & 3 & 193 & 0.014 & 65.73 & 0.46 & 100.000\\
96 & 10 & 865 & 0.056 & 163.77 & 5.83 & 99.996\\
192 & 3 & 385 & 0.040 & 180.59 & 6.08 & 99.183\\
192 & 10 & 1729 & 0.174 & 182.75 & 300.04 & 99.829\\
\bottomrule
\end{tabular*}

\end{table}

Chain time measures scenario construction, search time covers the basic rule, local improvement, and final objective validation, and LP time measures upper-bound computation.
For $n=192$ and $L=10$, constructing 1,729 chain scenarios takes 0.174 seconds on average, whereas the Cartesian support would contain $10^{192}$ combinations, counted analytically rather than enumerated.
 Search and bound computation remain substantially more expensive.
 Seven of the 18 DR-E searches reach the 180-second limit, including all six at $n=192$. The limit excludes LP computation; completing an evaluation and validating the final objective can make reported search times slightly exceed 180 seconds. Thus the reformulation controls scenario growth but does not make the remaining optimization uniformly easy.

\subsection{Dependence and Risk--Return Tradeoffs}\label{subsubsec:synthetic_comparison}

Table~\ref{tab:mat_oos} compares the unmixed policies with {N-E}. Under the Gaussian test copula, DR-E increases the common lower-tail metric by 4.12\% on average with almost unchanged mean revenue. Robust CVaR at $\alpha=0.75$ gives a larger tail increase, 9.42\%, with a 1.66\% mean reduction. The $t_4$ results are similar for this generator. Under independence, however, the same risk policy loses 2.72\% in mean for a 1.47\% tail increase; at $\alpha=0.10$, both metrics deteriorate. Thus protecting against adverse dependence is useful in the correlated environments tested, but can be unnecessarily conservative elsewhere.

\begin{table}[htbp]
\centering\small
\setlength{\tabcolsep}{4pt}
\caption{Paired changes from {N-E} (\%). Entries are means $\pm$ 95\% interval half-widths across 20 seed blocks.}
\label{tab:mat_oos}
\begin{tabular*}{\TSMSresultstablewidth}{@{\extracolsep{\fill}\hspace{\tabcolsep}}llrr}
\toprule
Environment & Policy & Mean & CVaR$_{0.10}$ \\
\midrule
Independent & DR-E & $-0.47\pm0.08$ & $+1.10\pm0.16$ \\
Independent & DR-CV$_{0.10}$ & $-11.75\pm0.70$ & $-4.11\pm0.53$ \\
Independent & DR-CV$_{0.50}$ & $-5.47\pm0.45$ & $+0.24\pm0.22$ \\
Independent & DR-CV$_{0.75}$ & $-2.72\pm0.23$ & $+1.47\pm0.20$ \\
Gaussian & DR-E & $-0.01\pm0.05$ & $+4.12\pm0.58$ \\
Gaussian & DR-CV$_{0.10}$ & $-9.84\pm0.64$ & $+11.94\pm0.97$ \\
Gaussian & DR-CV$_{0.50}$ & $-4.01\pm0.35$ & $+11.63\pm0.93$ \\
Gaussian & DR-CV$_{0.75}$ & $-1.66\pm0.18$ & $+9.42\pm0.74$ \\
$t_4$ & DR-E & $0.00\pm0.05$ & $+4.12\pm0.58$ \\
$t_4$ & DR-CV$_{0.10}$ & $-9.83\pm0.64$ & $+11.97\pm0.92$ \\
$t_4$ & DR-CV$_{0.50}$ & $-4.01\pm0.35$ & $+11.64\pm0.90$ \\
$t_4$ & DR-CV$_{0.75}$ & $-1.65\pm0.18$ & $+9.44\pm0.72$ \\
\bottomrule
\end{tabular*}
\end{table}

\begin{figure}[!htbp]
\centering
\includegraphics[width=\textwidth]{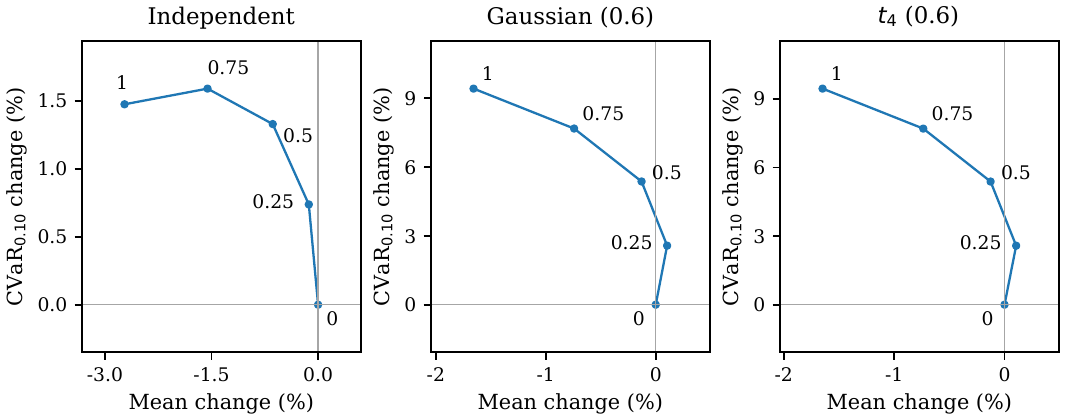}
{
\caption{Mixture-weight tradeoffs relative to {N-E} on the 400 core instances. Training $\alpha=0.75$; the evaluation tail level is $0.10$. Labels indicate $\lambda$. }
\label{fig:mat_tradeoff}
}
\end{figure}

{
Figure~\ref{fig:mat_tradeoff} shows how mixing changes this comparison at fixed $\alpha=0.75$. Under the Gaussian copula, $\lambda=0.25$ improves mean and tail revenues by $0.10\pm0.03$\% and $2.58\pm0.43$\%, respectively. At $\lambda=0.50$, the changes are $-0.13\pm0.06$\% and $+5.37\pm0.58$\%; the pure-risk endpoint gives $-1.66\pm0.18$\% and $+9.42\pm0.74$\%. The $t_4$ pattern is similar. A positive mean cost is therefore not inevitable at every weight, although greater protection eventually entails a larger cost in these tests. Under independence, tail performance is not even monotone in $\lambda$: the gain is 1.59\% at $0.75$ versus 1.47\% at $1$. The mixed formulation provides a tunable compromise, not a universally optimal weight or a guarantee of out-of-sample dominance.
}

\subsection{{Historical PJM Price Illustration}}\label{subsec:real_data_experiments}
{\href{https://www.pjm.com/markets-and-operations/etools/data-miner-2}{PJM Data Miner} day-ahead and real-time extracts provide 12 hubs and hours beginning at 08:00--19:00 EPT, giving 144 hub-hour items. For each day of July 2025, the preceding 60 real-time daily vectors form $P_0$, the current day-ahead prices define $a$, and the current real-time vector is reserved for evaluation.} {The prescribed marginals $P_i$ are the empirical marginals of $P_0$.} All 31 days are retained.

The primary laminar constraint allows 72 items overall, eight per hub, and three per contiguous four-hour block within a hub. These analyst-specified concentration limits are not PJM market rules or network constraints. Recourse observes the full real-time vector before selecting items; this is a stylized one-unit price-portfolio case, not an executable sequential trading backtest. Data processing, metric definitions, and the perfect-information upper bound are specified in Appendix~\ref{app:pjm_checks}.

\begin{table}[!htbp]
\centering\small
\setlength{\tabcolsep}{4pt}
\caption{Laminar PJM price portfolios over all 31 days of July 2025. {MIX labels give} $(\alpha,\lambda)$. Regret is the mean daily shortfall from the best of the eight reported policies. }
\label{tab:pjm-realdata}
\begin{tabular*}{\TSMSresultstablewidth}{@{\extracolsep{\fill}\hspace{\tabcolsep}}lrrrrr}
\toprule
Policy & Mean & CVaR$_{0.10}$ & $5\%$ quantile & Worst day & Regret \\
\midrule
{N-E} & 6716.00 & 3852.06 & 4192.69 & 3058.92 & 208.65 \\
DR-E & 6700.77 & 3883.79 & \textbf{4253.57} & 3084.82 & 223.88 \\
DR-CV$_{0.10}$ & 6733.87 & 3936.16 & 3877.40 & \textbf{3846.08} & 190.79 \\
{MIX} $(0.10,0.50)$ & 6776.24 & 4037.04 & 4070.28 & 3718.55 & 148.42 \\
{MIX} $(0.75,0.25)$ & 6760.13 & 3929.59 & 4246.84 & 3220.42 & 164.52 \\
{MIX} $(0.75,0.50)$ & \textbf{6792.30} & \textbf{4039.74} & 4191.61 & 3525.59 & \textbf{132.35} \\
{MIX} $(0.75,0.75)$ & 6769.06 & 3967.36 & 3995.06 & 3816.14 & 155.60 \\
DR-CV$_{0.75}$ & 6747.79 & 3937.69 & 3877.40 & \textbf{3846.08} & 176.86 \\
\bottomrule
\end{tabular*}
\end{table}

Table~\ref{tab:pjm-realdata} reports laminar results for the current solution protocol. Besides DR-E and pure-risk endpoints, it includes the complete $\alpha=0.75$ weight grid and the additional mixture $(\alpha,\lambda)=(0.10,0.50)$. The latter improves mean and tail revenues over {N-E} by 0.90\% and 4.80\%, respectively. At $(0.75,0.50)$ the corresponding gains are 1.14\% and 4.87\%. {The ranking depends on the metric: DR-E has the highest empirical $5\%$ quantile, while the two pure-CVaR configurations have the highest minimum daily revenue. {These results illustrate complementary aspects of downside performance rather than uniform dominance by a mixed policy.}} {With only 31 days, these tail comparisons are descriptive.}

\FloatBarrier
\section{Conclusion}\label{sec:conclusion}
Matroids are exactly the independence systems for which the comonotonic coupling of any finitely supported nonnegative candidate marginals minimizes expected recourse over the corresponding stochastic-dominance envelope for every feasible first-stage decision. On finite product spaces, we also characterize the ambiguity sets for which a prescribed comonotonic law minimizes every nondecreasing submodular objective. For matroid recourse, the resulting ambiguity condition gives a common worst law for expectation and lower-tail CVaR and yields exact stochastic reformulations.

We obtain matroid-dependent approximation guarantees and a deterministic EPTAS under cardinality constraints. Unless $P=NP$, there is no deterministic PTAS for general matroids and no deterministic FPTAS even under cardinality constraints. Two questions remain open: what is the best universal approximation ratio for general matroids, and which dependence restrictions exclude the comonotonic law but still permit tractable reformulations?

\clearpage
\appendix
\numberwithin{equation}{section}
\section{Proofs}
This appendix gives the theoretical proofs.

\subsection{Structural Proofs}
\label{app:proof_submodular}\label{app:proof_universal_ambiguity}\label{app:proof_matroid_characterization}\label{app:proof_crshp_reformulation}
\begin{proof}[Proof of Proposition~\ref{prop:submodular}]
Let $N=\mathcal M/S$ and $A_t(b)=\{i\in V\setminus S:b_i>t\}$. Negative-profit elements can be omitted by heredity. Every independent completion meets $A_t(b)$ in at most $r_N(A_t(b))$ elements; scanning positive prices in decreasing order gives a greedy set attaining these bounds simultaneously. Integrating the threshold counts therefore yields
\[
Q(S,b)=\int_0^\infty r_N(A_t(b))\,dt.
\]
The threshold sets of $b\lor c$ and $b\land c$ are respectively $A_t(b)\cup A_t(c)$ and $A_t(b)\cap A_t(c)$. Integrating rank submodularity proves~\eqref{eq:submodular} for $Q(S,\cdot)$. Coordinatewise monotonicity follows directly from the maximization over the same feasible completions.
\end{proof}

\begin{proof}[Proof of Proposition~\ref{prop:universal_ambiguity}]
If $P^*\in\mathcal A\subseteq\mathcal U$, comonotonizing any $P\in\mathcal A$ and then lowering its quantiles gives
\[
\mathbb E_P[f]\ge\mathbb E_{P^\uparrow}[f]\ge\mathbb E_{P^*}[f].
\]
The first inequality is~\eqref{eq:inf_submodular}, the second uses monotonicity, and feasibility of $P^*$ gives the minimum identity. This also proves sufficiency for continuous tests on compact product spaces.

Conversely, univariate nondecreasing tests $h(b_i)$ force $\mathcal A\subseteq\mathcal U$. To force $P^*\in\mathcal A$ on the finite space, put
\[
f_C(b)=Cz-z^2,\qquad z=\sum_i b_i,\qquad
C=1+2\sum_i\max_{t\in\Xi_i}|t|.
\]
This function is strictly increasing on the bounding box. For incomparable $b,c$, writing $u=\sum_i(b_i-c_i)^+$ and $v=\sum_i(c_i-b_i)^+$ gives the strict submodular gap $2uv>0$. For fixed marginals, uncrossing positive mass at $b,c$ to $b\wedge c,b\vee c$ strictly lowers expectation. Hence every minimizer has chain support and is the unique comonotonic law: its lower-orthant probabilities are the minima of the marginal CDF values. If a marginal strictly dominates $P_i^*$, strict increase of $f_C$ makes the comonotonic expectation strictly larger than under $P^*$. Thus $P^*$ uniquely minimizes $f_C$ over $\mathcal U$. Closedness of $\mathcal A$ in the finite probability simplex ensures attainment, so the asserted identity forces $P^*\in\mathcal A$.

\end{proof}

\begin{proof}[Proof of Proposition~\ref{prop:matroid_characterization}]
For a matroid, Proposition~\ref{prop:submodular} and the preceding quantile comparison prove (iii) on every envelope; (iii) implies (ii). For (ii)$\Rightarrow$(i), choose $\Xi=[0,1]^n$ and let $r(A)=Q_{\mathcal D}(\varnothing,\mathbf1_A)$. The laws with equiprobable outcomes $(\mathbf1_A,\mathbf1_B)$ and $(\mathbf1_{A\cap B},\mathbf1_{A\cup B})$ share their marginals. The second is comonotonic, and both belong to the corresponding envelope, so (ii) gives
\[
r(A)+r(B)\ge r(A\cap B)+r(A\cup B).
\]
If augmentation failed for $A,B\in\mathcal D$, $|A|<|B|$, every $e\in B\setminus A$ would satisfy $r(A\cup\{e\})=r(A)$. Submodularity then gives $r(A\cup B)=|A|<|B|\le r(A\cup B)$, a contradiction.
\end{proof}

\begin{proof}[Proof of Theorem~\ref{prop:CR2C}]
Apply the sufficient comparison to the continuous nondecreasing submodular function $Q(S,\cdot)$. Each finite marginal contributes at most $m_i^*-1$ interior quantile breakpoints; merging them gives at most $\sum_i m_i^*-n+1$ ordered scenarios. The candidate depends only on its marginals, proving simultaneous worst-case optimality and the pointwise reformulation.
\end{proof}

\subsection{Proof of Theorem~\ref{thm:final_reformulation}}
\label{app:proof_final_cvar_reformulation}\label{app:proof_matroid_characterization_cvar}
\begin{proof}
Fix $S,\eta$ and put $g(q)=\min\{q-\eta,0\}$. For $q_0=Q(S,b\wedge c)$, $q_3=Q(S,b\vee c)$, order $q_1=Q(S,b)\le q_2=Q(S,c)$ by interchanging $b,c$ if necessary. Monotonicity and submodularity give
$q_0\le q_1\le q_2\le q_3$ and $q_1-q_0\ge\Delta:=q_3-q_2\ge0$. Since $g$ is nondecreasing and concave,
\[
g(q_1)-g(q_0)\ge g(q_0+\Delta)-g(q_0)
\ge g(q_2+\Delta)-g(q_2)=g(q_3)-g(q_2).
\]
Thus $g\circ Q$ is continuous, nondecreasing and submodular. The expectation comparison holds for each $\eta$; maximizing $\eta+\alpha^{-1}\mathbb E[g(Q)]$ proves CVaR worst-case optimality without interchanging extrema.

For finite ordered scenarios put $q_j=Q(S,b^{(j)})$. Then $q_1\ge\cdots\ge q_m$, and $\eta=q_{j_\alpha}$ satisfies $P^*(Q<\eta)\le\alpha\le P^*(Q\le\eta)$, including ties. Substitution gives
\[
\mathrm{CVaR}_{\alpha,P^*}(Q)
=\frac{(\alpha-\bar W_{j_\alpha+1})q_{j_\alpha}
+\sum_{j>j_\alpha}w^{(j)}q_j}{\alpha}
=\mathbb E_{\widetilde P_\alpha}[Q].
\]
The weights depend only on the scenario order and take $O(m)$ time to compute.
\end{proof}

\begin{proof}[Fixed-risk matroid characterization]
For fixed $\alpha\in(0,1]$, the risk comparison above proves sufficiency over each stochastic-dominance envelope. For necessity, use $\Xi=[0,1]^n$, put $r(A)=Q_{\mathcal D}(\varnothing,\mathbf1_A)$ and compare
\[
\begin{aligned}
P&=\tfrac\alpha2\delta_{\mathbf1_A}+\tfrac\alpha2\delta_{\mathbf1_B}
 +(1-\alpha)\delta_{\mathbf1_{A\cup B}},\\
P^*&=\tfrac\alpha2\delta_{\mathbf1_{A\cap B}}
 +(1-\tfrac\alpha2)\delta_{\mathbf1_{A\cup B}}.
\end{aligned}
\]
These laws have identical marginals, $P^*$ is comonotonic, and both belong to its envelope. Their lower-$\alpha$ recourse averages are respectively $[r(A)+r(B)]/2$ and $[r(A\cap B)+r(A\cup B)]/2$, also when values tie. Universal worst-case optimality of $P^*$ therefore forces rank submodularity, and the preceding augmentation argument proves necessity.
\end{proof}

\subsection{Proof of Lemma~\ref{lem:nonnegative_reduction}}
\label{app:proof_nonnegative_reduction}
\begin{proof}
Fix $S\in\mathcal I$ and let $S^0=S\setminus\{i\in V:a_i<0\}$. Deleting negative-valued elements from a recourse set preserves feasibility, so truncating $b$ does not change the optimal recourse value. Since $S^0\subseteq S$, every completion feasible after $S$ is also feasible after $S^0$. Hence, for every realization of $b$,
\[
\begin{aligned}
Q(S,b^+)&=Q(S,b)\le Q(S^0,b),\\
a(S^0)&=\sum_{i\in S}a_i^+\ge a(S).
\end{aligned}
\]
Taking expectations proves the recovery inequality. The original objective is no larger than the truncated objective at each $S$, while recovery gives the reverse inequality between their maxima. Thus the optimal values coincide and approximation guarantees transfer.
\end{proof}

\subsection{Proof of Theorem~\ref{thm:matroid_combined}}\label{app:proof_matroid_combined}
\subsubsection{Approximation guarantee and exact solvability}\label{app:proof_matroid_algorithms}
\begin{proof}
Matroid greedy and the partition of $B_G$ according to $a_i>\mu_i$ give
\[
F(S_G)\ge G:=\sum_{i\in B_G}v_i
=\max_{S\in\mathcal I}\{a(S)+Q(S,\mu)\}.
\]
Indeed, any feasible pair $(S,T)$ has $a(S)+\mu(T)\le v(S\cup T)\le G$, and the partition attains equality. Since $F(S)\le a(S)+\sum_{i\notin S}\mu_i\le\sum_i v_i$, rank integration gives $G\ge\gamma(\mathcal M)\sum_i v_i\ge\gamma(\mathcal M)\mathrm{OPT}$. The candidates $S_G$ and $\varnothing$ give $F(\widehat S)\ge\max\{G,W\}$.

Put $D=D(\mathcal M)$. Every cocircuit of a minor is contained in an original cocircuit, by duality from the circuit characterization of minors \citep{oxley2011matroid}. For a nonempty restriction $N|A$ of a loopless minor, the fundamental cocircuits of a basis cover $A$, so $|A|\le D r_N(A)$. Applying rank integration to the loopless part $N_S$ of $\mathcal M/S$ yields
\[
Q(S,\mu)\ge D^{-1}\sum_{i\in E(N_S)}\mu_i
\ge D^{-1}\sum_jQ(S,d^j).
\]
This is also valid when $N_S$ is empty. At an optimum with value $A^*+B^*$, we have $G\ge A^*+B^*/D$, $W\ge B^*$ and therefore
\[
\mathrm{OPT}\le G+(1-1/D)W\le(2-1/D)F(\widehat S).
\]

For exact two-scenario optimization make three copies $i^0,i^1,i^2$, weighted by $a_i,d_i^1,d_i^2$, of each element. The first matroid makes $i^0,i^1$ parallel extensions of $i$ and the $i^2$ copies free; the second makes $i^0,i^2$ parallel and the $i^1$ copies free. Common independent sets correspond exactly to triples $(S,T_1,T_2)$ with $S\cap T_j=\varnothing$ and $S\cup T_j\in\mathcal I$, allowing $T_1,T_2$ to overlap. Each oracle uses duplicate checks and an original independence query. Weighted matroid intersection solves~\eqref{eq:two_scenario_subproblem} in polynomial time \citep{frank1981weighted}; a zero scenario covers $m=1$.

Omitted recourse is at most $\sum_{j\notin J}W_j$, so
\[
\mathrm{OPT}\le H_J+(1-\sigma_2)W
\le F(S_J)+(1-\sigma_2)W\le(2-\sigma_2)F(\widehat S).
\]
When $m\le2$, $J$ contains all scenarios and $S_J$ is optimal. All objective evaluations are greedy optimizations on contractions.
\end{proof}

\subsubsection{Hardness with three scenarios}
\begin{proof}
Maximum independent set has no PTAS on graphs of maximum degree three unless $P=NP$ \citep{AlimontiKann2000}. Start with such a graph $G=(U,E)$, $N=|U|$, $q=|E|\ge1$. Replace each edge $uv$ by $u-u_e-v_e-v$, obtaining $H$. The edges of $H$ can be colored with three colors: choose distinct colors for the endpoint edges incident to each original vertex, then choose a middle-edge color different from its two endpoint colors. Each color class is a matching.

For $X\subseteq U$, the maximum number of internal vertices selectable on the subdivided paths is $q-e_G(X)$. Thus
\[
\alpha(H)=q+\max_X(|X|-e_G(X))=q+\alpha(G).
\]
Deleting positive-degree vertices never decreases $|X|-e_G(X)$, proving the identity. Applied to $J\cap U$ for an independent set $J$ of $H$, this also recovers an independent set of $G$ of size at least $|J|-q$.

Use the graphic matroid of $H$ with an added root and one spoke to every vertex, adapting \citet{escoffier2010two}. Every edge has first-stage value 1. Scenario $j$, of probability $1/3$, gives value 3 to color-$j$ edges of $H$ and zero to all other edges.

Any first-stage $H$ edge can be deleted and added back in recourse whenever necessary: its expected later value is exactly 1, and retaining the original union preserves feasibility. Thus restricting first-stage choices to spokes loses no value. For the spokes on $X\subseteq V(H)$, a color edge is a loop after contraction exactly when both endpoints lie in $X$. All other edges in a color matching can be added together. Hence
\[
F(S_X)=|X|+3q-e_H(X),\qquad
\mathrm{OPT}=3q+\alpha(H)=4q+\alpha(G).
\]
Thus any output yields an independent set of $G$ of size at least $F(S)-4q$, by deleting first-stage $H$ edges and pruning $H[X]$. Since $q\le3N/2\le6\alpha(G)$, a $(1-\eta/25)$-approximate output gives a $(1-\eta)$-approximation for independent set. This proves the hardness claim in (b).
\end{proof}

\subsubsection{Inapproximability above \texorpdfstring{$4/5$}{4/5}}
\begin{proof}
It is NP-hard to distinguish MAX-E3-LIN-2 systems (three distinct variables per equation) with satisfied fraction at least $1-\eta$ from those with fraction at most $1/2+\eta$ \citep[Theorem~5.4]{hastad2001optimal}. Completeness is near-perfect, not perfect.

Take $t$ disjoint copies of a source system, for a constant $t\ge1/(2\eta)$. Write $N$ and $M$ for the resulting variable and equation counts, and $c_i$ for occurrence counts, deleting unused variables. Then $\sum_i c_i=3M$ and $c_{\max}\le M/t$.
In $\mathbb F_2^{N+1}$, with basis $e_1,\ldots,e_N,v$, create elements
\[
u_i^0=e_i,\quad u_i^1=e_i+v,\qquad
h_j=e_{i_j}+e_{k_j}+e_{\ell_j}+(1-r_j)v
\]
for equation $x_{i_j}\oplus x_{k_j}\oplus x_{\ell_j}=r_j$. The columns explicitly represent a binary linear matroid. Set $a(u_i^0)=a(u_i^1)=c_i/2$, $a(h_j)=0$. Scenario $j$, of probability $1/M$, has second-stage value $M$ only on $h_j$. Let $A=3M/2$ and $a_{\max}=c_{\max}/2\le\eta M$.

A complete assignment $\xi$ gives an independent set $S_\xi=\{u_i^{\xi_i}\}_i$. Its span contains $h_j$ exactly when the corresponding equation is violated, so
\[
F(S_\xi)=A+\mathrm{SAT}(\xi).
\]
We must also bound every other feasible first-stage set. Delete all zero-value $h_j$ from it, which only relaxes recourse. If no variable has both copies selected, let $U_0$ be the unselected variables, $C$ the already determined satisfied equations, and $L$ the number of equations touching $U_0$. Its value is
\[
A-\tfrac12\sum_{i\in U_0}c_i+C+L.
\]
Randomly completing the unselected variables has expected value $A+C+L/2$, no smaller because $\sum_{i\in U_0}c_i\ge L$; some complete assignment is therefore at least as good.

Independence permits at most one doubled variable, since two doubled pairs sum to zero. If variable $d$ is doubled, $v$ lies in the span. Let $z_j$ count the unselected variables of equation $j$. An $h_j$ can then be added exactly when $z_j>0$. Consequently
\[
F(S)=A+a_d+\sum_j\left(\mathbf1_{\{z_j>0\}}-z_j/2\right)
\le A+a_{\max}+M/2.
\]
Thus YES instances have $\mathrm{OPT}\ge(5/2-\eta)M$, and every NO solution has value at most $(2+2\eta)M$. For any fixed $\rho>4/5$, choose $\eta$ with $\rho(5/2-\eta)>2+2\eta$. A ratio-$\rho$ output distinguishes this gap in polynomial time. The matrix and all scenarios have polynomial encoding length, proving (c).
\end{proof}

\subsubsection{Transfer to robust models}\label{app:robust_chain_embedding}
Fix a rational $0<\delta<1$ and an integer $R=1+\lceil1/\delta\rceil$. From the weighted scenarios $d^1,\ldots,d^m$, construct
\[
\widehat p_j=\frac{R^{m-j}}{\sum_{\ell=1}^m R^{m-\ell}},
\qquad
\widehat b^j=\sum_{\ell=1}^j\frac{d^\ell}{\widehat p_\ell}.
\]
The vectors $\widehat b^j$ form an ascending chain, and
$\widehat p_j\widehat b^j=d^j+\sum_{\ell<j}R^{-(j-\ell)}d^\ell$.
With the first-stage data unchanged, monotonicity, homogeneity, and subadditivity of $Q$ yield, for every feasible $S$,
\[
\begin{aligned}
0\le\widehat F(S)-F(S)
&\le\sum_{\ell=1}^m Q(S,d^\ell)\sum_{j>\ell}R^{-(j-\ell)}\\
&\le W/(R-1)\le\delta\,\mathrm{OPT}.
\end{aligned}
\]
Here $\sum_\ell Q(S,d^\ell)\le W\le\mathrm{OPT}$ by feasibility of waiting on all elements. The reduction does not increase the scenario count and has encoding length polynomial in the original input and $\log(1/\delta)$, since $R^m$ has $O(m\log R)$ bits.

A $\rho$-approximate chain solution is $(\rho-\delta)$-approximate for the original instance. Taking $\delta=\varepsilon/2$ and using a $(1-\varepsilon/2)$-approximation transfers the PTAS and FPTAS exclusions; choosing a fixed $\delta<\rho-4/5$ transfers the $4/5$ exclusion. By Theorem~\ref{prop:CR2C}, the chain law is the worst coupling of its own marginals. For fixed rational $\alpha$, scale its masses by $\alpha$ and add $1-\alpha$ to the largest scenario. This is still a chain, and lower-tail truncation in Theorem~\ref{thm:final_reformulation} recovers the original chain objective. The reduction allows large prices and small probabilities.

\subsection{Proof of Theorem~\ref{thm:cardinality_eptas}}\label{app:proof_eptas}
\subsubsection{Deterministic approximation scheme}\label{app:proof_eptas_scheme}
\begin{lemma}[Hinge representation]\label{prop:tsmscore-global-hinges}
Use $\rho_j,c_i$ from~\eqref{eq:eptas_charges}, put $T_0=\sum_j\rho_j$ and $e_i^j=(d_i^j-\rho_j)_+$. Order each $e^j$ decreasingly with fixed tie-breaking. For $h=(j,\ell)$, $1\le\ell\le k$, let $P_h$ be its first $\ell$ elements, $C_h=V\setminus P_h$, $b_h=k-\ell$, and $\Delta_h=e^j_{(\ell)}-e^j_{(\ell+1)}$, with $e^j_{(k+1)}=0$ also when $k=n$. The optimized LP recourse gives
\begin{equation}\label{eq:tsmscore-global-hinge}
H(x)=W+\sum_i(a_i-T_0-c_i)x_i-\sum_h\Delta_h(x(C_h)-b_h)_+.
\end{equation}
Moreover $H(\mathbf1_S)=F(S)$ and
\begin{equation}\label{eq:tsmscore-charge-identities}
\sum_{h:i\in P_h}\Delta_h=c_i,\qquad
W=kT_0+\sum_h\ell(h)\Delta_h,\qquad \sum_i c_i\le W.
\end{equation}
\end{lemma}
\begin{proof}
Put $s=x(V)$. Fractional greedy recourse fills $k-s$ units with coefficients at least $\rho_j$: for $k<n$ the original top $k+1$ elements have availability at least $k+1-s$, and for $k=n$ the baseline is zero. Integrating the excess levels gives
\[
(k-s)\rho_j+\sum_{\ell=1}^k\Delta_{j\ell}
\min\{k-s,\ell-x(P_{j\ell})\}.
\]
Use $\min\{k-s,\ell-x(P_h)\}=\ell-x(P_h)-(x(C_h)-b_h)_+$ and sum over scenarios to obtain~\eqref{eq:tsmscore-global-hinge}. Telescoping proves~\eqref{eq:tsmscore-charge-identities}; integral $x$ has integral optimal recourse. Zero-weight layers may be omitted, but positive-weight layers with $\ell=k$ remain.
\end{proof}

\begin{lemma}[Deterministic light-element rounding]\label{lem:tsmscore-light-element-rounding}
In any feasible branch of~\eqref{eq:tsmscore-global-lp}, let $x$ be an optimal rational first-stage vector with value $L$. Freeze all integral coordinates and put $I=\{i:0<x_i<1\}$. If $c_i\le\tau$ on $I$, a deterministic polynomial-bit-complexity algorithm preserves the frozen coordinates and returns a feasible set with
\begin{equation}\label{eq:tsmscore-light-rounding-loss}
F(S)\ge L-5\sqrt{\tau L}.
\end{equation}
\end{lemma}
\begin{proof}
The case $I=\varnothing$ is exact. Otherwise put $\mu=x(I)>0$, $v_h=x(C_h)-b_h$ and $u_h=x(I\cap P_h)$. The charge identity gives
\begin{equation}\label{eq:tsmscore-light-weighted-mass}
\sum_h\Delta_hu_h=\sum_{i\in I}c_ix_i\le\tau\mu.
\end{equation}
The hinge epigraph LP has rational dual multipliers $\lambda\ge0$, $0\le\zeta_h\le\Delta_h$ satisfying
\begin{equation}\label{eq:tsmscore-light-dual}
\begin{gathered}
\zeta_h=\Delta_h\ (v_h>0),\quad \zeta_h=0\ (v_h<0),\quad
\lambda(k-x(V))=0,\\
a_i-T_0-c_i-\sum_{h:i\in C_h}\zeta_h=\lambda\quad(i\in I).
\end{gathered}
\end{equation}
Indeed, introduce $w_h\ge0$, $w_h\ge x(C_h)-b_h$ in~\eqref{eq:tsmscore-global-hinge}; stationarity and complementary slackness give these conditions. Let $U=\sum_h\zeta_h$, $U'=U+\lambda$. Then $a_i-T_0=U'+c_i-\sum_{h:i\in P_h}\zeta_h\ge U'$ on $I$, so
\begin{equation}\label{eq:tsmscore-light-dual-mass}
L\ge\sum_{i\in I}a_ix_i\ge\mu U'.
\end{equation}

For an integral $z\in\{0,1\}^I$ of size $q\le\mu$, extend it by the frozen coordinates and put
\[
t'=\mu-q,\quad N_h(z)=z(I\cap P_h),\quad
\kappa_h=x(C_h\setminus I)-b_h\in\mathbb Z.
\]
Thus $v_h=\kappa_h+\mu-u_h$ and $v_h(z)=\kappa_h+q-N_h(z)$. Subtracting the hinge objectives and using~\eqref{eq:tsmscore-light-dual} gives the exact feasible-rounding loss
\begin{equation}\label{eq:tsmscore-light-exact-loss}
L-H(z)=\lambda t'+\sum_h\{\zeta_h(-v_h(z))_+
+(\Delta_h-\zeta_h)(v_h(z))_+\}.
\end{equation}
The cancellation uses $\zeta_hv_h=\Delta_h(v_h)_+$. A positive $\zeta_h$ requires $v_h\ge0$; a positive $\Delta_h-\zeta_h$ requires $v_h\le0$.

\emph{Easy cases.} If $U'=0$, choose $z=0$: active terms vanish and all other hinges remain nonpositive, so the loss is zero. If $U'\ge\tau\mu$ and $U'>0$, take $q=\lfloor\mu\rfloor$ and $p_i=qx_i/\mu$. Here $\lambda t'=0$, since $\lambda>0$ implies integral $\mu$. On the $q$-slice, active hinges have integral $\kappa_h+q\ge0$ and hence $(-v_h(z))_+\le N_h(z)$; inactive hinges satisfy $(v_h(z))_+\le u_h$. The affine estimator
\[
Q(z)=\sum_h\{\zeta_hN_h(z)+(\Delta_h-\zeta_h)u_h\}
\]
therefore dominates the loss and has $Q(p)\le\tau\mu$. Select the $q$ smallest coefficients of $Q$. This minimizes $Q$ over the cardinality polytope containing $p$, and gives loss at most $\tau\mu\le\sqrt{\tau\mu U'}\le\sqrt{\tau L}$, including $q=0$.

\emph{Remaining case.} Suppose $0<U'<\tau\mu$. Set $t_* =\sqrt{\tau\mu/U'}>1$ and $t=\lceil t_*\rceil$. If $\mu\le t$, choose $z=0$; inactive losses vanish and active losses sum to at most $\mu U'\le tU'\le2\sqrt{\tau\mu U'}$. Otherwise set
\[
q=\lfloor\mu\rfloor-t\ge0,\quad t'=\mu-q,\quad
\alpha=q/\mu,\quad p_i=\alpha x_i.
\]
For integral cardinality-$q$ vectors put $Z_h=N_h(z)-\alpha u_h$ and $b'_h=t'(1-u_h/\mu)$. Then
\[
v_h(z)=v_h-b'_h-Z_h.
\]
For active hinges use $|Z_h|\le(Z_h^2+t^2)/(2t)$; for inactive hinges with $u_h<\mu$ use $(-Z_h-b'_h)_+\le Z_h^2/(4b'_h)$. If $u_h=\mu$, all fractional coordinates lie in $P_h$, so $Z_h=b'_h=0$ and the inactive loss is zero.

To bound and minimize these squares, choose $A_h=I\cap P_h$ if $u_h\le\mu/2$ and $A_h=I\setminus P_h$ otherwise. Write $w_h=x(A_h)=\min\{u_h,\mu-u_h\}$ and
$D_h(z)=(z(A_h)-\alpha w_h)^2$. On the $q$-slice $D_h(z)=Z_h^2$, since the complementary centered counts are negatives. Therefore the quadratic estimator
\begin{equation}\label{eq:tsmscore-light-estimator}
\begin{aligned}
Q(z)={}&\lambda t'+\sum_h\zeta_h\left(b'_h+
\frac{D_h(z)+t^2}{2t}\right)\\
&+\sum_{h:u_h<\mu}\frac{(\Delta_h-\zeta_h)D_h(z)}{4t'(1-u_h/\mu)}
\end{aligned}
\end{equation}
dominates~\eqref{eq:tsmscore-light-exact-loss}. For the calculation only, let independent Bernoulli coordinates have means $p_i$. Then $\mathbb E_pD_h\le\alpha w_h$. Using $w_h/(1-u_h/\mu)\le2u_h$,~\eqref{eq:tsmscore-light-weighted-mass} and $\lambda t'+\sum_h\zeta_hb'_h\le t'U'$ gives
\begin{equation}\label{eq:tsmscore-light-estimator-expectation}
\mathbb E_pQ\le t'U'+\frac{\tau\mu}{2t}+\frac{Ut}{2}
+\frac{\tau\mu}{2t'}\le5\sqrt{\tau\mu U'}\le5\sqrt{\tau L}.
\end{equation}
Since $t_*\le t\le2t_*$ and $t_*\le t'<3t_*$, the four terms are at most $3R$, $R/2$, $R$ and $R/2$, where $R=\sqrt{\tau\mu U'}$.

\emph{Deterministic implementation.} Multilinearize $Q$ by replacing $z_i^2$ with $z_i$. Every pair coefficient is nonnegative, so its extension $\overline Q$ is concave on each exchange line $p+\theta(\mathbf e_i-\mathbf e_j)$. For two fractional coordinates choose the smaller-value endpoint
\[
\theta\in\{\max(-p_i,p_j-1),\ \min(1-p_i,p_j)\}.
\]
This preserves the integer sum $q$, makes a coordinate integral and never increases $\overline Q$. At most $|I|$ exchanges yield an integral $z$ with
$L-H(z)\le Q(z)\le\overline Q(p)=\mathbb E_pQ$, proving~\eqref{eq:tsmscore-light-rounding-loss}. This is a quadratic endpoint-rounding argument in the pipage framework \citep{AgeevSviridenko2004}; the algorithm does not sample.

There are at most $mk$ layers. Exact primal-dual LP solutions have polynomial encoding length; compute $t$ by rational comparisons of $t^2U'$ with $\tau\mu$. The estimator has polynomially many rational coefficients and positive denominators of polynomial bit length. Endpoint coordinates are sums or sums minus one, so a common denominator of the initial coordinates remains valid. All evaluations, exchanges and the affine minimization above therefore have polynomial bit complexity.
\end{proof}

\begin{proof}[Completion of Theorem~\ref{thm:cardinality_eptas}(a)]
If $W=0$, all recourse coefficients vanish and the stated greedy solution is exact. Otherwise~\eqref{eq:tsmscore-charge-identities} gives $|B|\le50/\varepsilon^2$. Each branch is feasible at $x=\mathbf1_T,y=0$, and all unfixed fractional coordinates have charge at most $\tau$. In the branch $T=S^*\cap B$ of an optimum, $L\ge\mathrm{OPT}$, while every branch satisfies
\[
L\le\operatorname{Top}_k(a)+W\le2\mathrm{OPT}.
\]
The light-element lemma yields
\[
F(S)\ge L-5\sqrt{\tau L}
\ge\mathrm{OPT}-\varepsilon\sqrt{W\mathrm{OPT}}
\ge(1-\varepsilon)\mathrm{OPT}.
\]
Elements fixed to zero remain available for recourse. Taking the best of at most $2^{50/\varepsilon^2}$ branches, with polynomial-bit LP solving, rounding and evaluation, proves~\eqref{eq:eptas_runtime}.
\end{proof}

\subsubsection{Exclusion of an FPTAS}\label{app:proof_precision}
\begin{proof}
Apply the reduction of \citet[Section~3]{he2012sell} to a Set Cover instance with $n$ sets and $m$ elements, each covered by at least one set. Use $k=n-1$, weighted values $d_i^j=0$ if set $i$ covers element $j$ and $1$ otherwise, and $a_i=1+\sum_jd_i^j$. For $D=V\setminus S$, recourse in each scenario omits a cheapest element of $D$, so
\[
F(S)=C-|D|-u(D),\qquad C=\sum_i a_i\le n(m+1),
\]
where $u(D)$ counts the elements not covered by $D$. Adding one set per uncovered element shows that $\min_{D\ne\varnothing}(|D|+u(D))$ is the minimum cover size. The objective is integral, so an FPTAS run with $\varepsilon=1/[2n(m+1)]$ would recover the exact optimum in polynomial time. The chain embedding in Appendix~\ref{app:robust_chain_embedding} transfers this exclusion to the stated robust subclasses.
\end{proof}

\section{Experimental and Implementation Details}\label{app:numerical_details}

\subsection{Synthetic Marginals and Test Distributions}\label{app:test_distributions}

{
In the three-point family, draw independent integer counts $\ell_i,h_i$ uniformly from $\{12,\ldots,42\}$ and $g_i\sim U[0.15,0.85]$. The support and probabilities are
\[
\mu_i(1-g_i,\,1,\,1+g_i\ell_i/h_i),\qquad
\frac{1}{120}(\ell_i,\,120-\ell_i-h_i,\,h_i).
\]
For ten-point marginals, draw lower and upper multipliers from $U[0.15,0.85]$ and $U[1.2,2.4]$, respectively, and eight independent uniform multipliers between these endpoints. Assign one observation to each support point and allocate the remaining 110 using normalized independent weights drawn from $U[0.2,1.2]$. Round these allocations down, then assign the residual by decreasing fractional part, breaking ties by index. Rescale the support to mean $\mu_i$. Each marginal's 120 observations are independently permuted to form the nominal joint sample. The same supports, counts, test draws, and matroid are retained when varying $\theta$ within a seed and marginal profile. Formal experimental seeds are distinct from pilot seeds.

For each test environment, set $b_i=G_i^{-1}(U_i)$, where $G_i$ is the ordinary cumulative distribution function of the training marginal and $G_i^{-1}$ its nondecreasing generalized inverse, distinct from the reversed quantile used in Section~\ref{sec:CRSHP}. Independence uses independent uniform $U_i$. For the Gaussian environment, draw
\[
Z_i=\sqrt{0.6}\,Z_0+\sqrt{0.4}\,Z_i',\qquad U_i=\Phi(Z_i),
\]
where $Z_0,Z_i'$ are independent standard normals and $\Phi$ is the standard normal distribution function. For the $t_4$ environment, independently draw $G\sim\chi_4^2$ and set $U_i=T_4(Z_i/\sqrt{G/4})$, where $T_4$ is the univariate $t_4$ distribution function and the same $G$ is shared by all items. These constructions preserve the prescribed marginal laws; individual finite test samples need not reproduce their atom frequencies exactly. The parameter $0.6$ specifies the latent correlation, not necessarily the Pearson correlation of the resulting discrete prices.

For Table~\ref{tab:mat_scale}, draw $L$ support multipliers independently from $U[0.2,2.2]$ and $L$ probability weights independently from $U[0.2,1.2]$ for each item. Normalize the weights and rescale the sorted support to mean $\mu_i$, retaining the first-stage price rule and laminar quotas of Section~\ref{subsec:synthetic_experiments}. Without a common probability grid, the union of marginal cumulative breakpoints has at most $n(L-1)$ interior points, yielding at most $n(L-1)+1$ chain scenarios.
}

\subsection{Solution and Evaluation Methods}\label{app:local_improvement}

{
After the nonnegativity reduction, we choose the better of $S_G$ and $\varnothing$ under $F$. Let $S_0$ be this set after deleting elements with negative original first-stage values (Lemma~\ref{lem:nonnegative_reduction}). We start local improvement from $S_0$. For $S\in\mathcal{I}$, use the neighborhood
\[
\begin{aligned}
\mathcal{N}(S)={}&\{S\setminus\{i\}:i\in S\}\\
&{}\cup\{S\cup\{j\}:j\notin S,\ S\cup\{j\}\in\mathcal{I}\}\\
&{}\cup\{(S\setminus\{i\})\cup\{j\}:i\in S,\ j\notin S,
\ (S\setminus\{i\})\cup\{j\}\in\mathcal{I}\}.
\end{aligned}
\]
Evaluate every candidate using its own model's full objective and matroid-greedy recourse on all remaining items. Scan deletions, additions, and exchanges in that order, with increasing item indices. Keep the best improving candidate up to the fixed tolerance $\varepsilon=10^{-9}\max\{1,|F(S_0)|\}$. Cache previously evaluated sets. Stop when no neighbor improves by more than $\varepsilon$, after 50 improving iterations, or after 50,000 new objective evaluations. If the evaluation cap interrupts a scan, retain the best improvement found so far and record the cap, not local optimality. Running times include computation of $S_0$, local improvement, and the final objective recheck. No test outcomes enter this procedure.

The scalability experiment in Table~\ref{tab:mat_scale} additionally stops initiating new neighbor evaluations after 180 seconds; finishing an evaluation and checking the final objective may add overhead. This limit excludes LP upper-bound computation and is not imposed on the other synthetic or PJM searches. Every accepted move is feasible and improves the complete training objective, so $F(S_{\rm out})\ge F(S_0)$.
{The experimental LP relaxes the first-stage and scenario-recourse indicators $x_i,y_i^j$ to $[0,1]$, subject to $x_i+y_i^j\le1$ and $\sum_{i\in A}(x_i+y_i^j)\le q_A$ for each laminar quota $(A,q_A)$ and scenario $j$.}
{For an LP relaxation $\max\{c^\top z:Hz\le h,\ 0\le z\le1\}$, store a nonnegative inequality multiplier $y$.} Independently reconstructing $H,h,c$ gives the upper bound
\[
U(y)=h^\top y+\sum_\ell\bigl(c_\ell-(H^\top y)_\ell\bigr)_+,
\]
because $c^\top z\le h^\top y+(c-H^\top y)^\top z\le U(y)$ for every feasible $z$. {A relative $10^{-10}$ numerical allowance is added {for floating-point evaluation, not as an exact-arithmetic certificate}.} Tables~\ref{tab:mat_quality} and~\ref{tab:mat_scale} use this bound {except where a complete small-instance solve provides $U$}. The ratio $F(S)/U$ is a lower bound on $F(S)/\mathrm{OPT}$, not a comparison of different model objectives.

For each fixed model, test environment, and revenue metric, compute the paired percentage change from {TSMS} in each parameter cell, then average over the 20 cells within each seed. If these seed averages are $\Delta_1,\ldots,\Delta_{20}$, the reported mean and approximate 95\% interval are
\[
\bar\Delta=\frac1{20}\sum_{h=1}^{20}\Delta_h,
\qquad
\bar\Delta\pm t_{0.975,19}\frac{s_\Delta}{\sqrt{20}},
\]
where $s_\Delta$ is their sample standard deviation. Thus independent seeds, rather than the correlated cells within a seed, are the replication units. All models use the same test draws within an instance and environment.
}

\subsection{PJM Data and Evaluation}\label{app:pjm_checks}

{
Day-ahead and real-time total LMPs are matched by date, hub, and hour beginning in Eastern Prevailing Time (EPT). All required entries are present and unique; no prices are imputed. The preceding 60 real-time daily vectors receive probabilities $1/60$ in $P_0$, preserving within-day dependence without independently permuting prices. The current real-time vector is reserved for evaluating that day's policy. Training windows roll forward chronologically and may overlap.

Each policy is evaluated as $a(S)+Q(S,b)$ on the same realized prices. Monthly mean revenue and lower-tail CVaR are computed across all 31 daily revenues. In particular, if $R_{(1)}\le\cdots\le R_{(31)}$ are their order statistics, the empirical tail metric is
\[
\operatorname{CVaR}_{0.10}
=\frac{R_{(1)}+R_{(2)}+R_{(3)}+0.1R_{(4)}}{3.1}.
\]

{The $5\%$ quantile uses the empirical inverse CDF without interpolation, giving $R_{(\lceil0.05\times31\rceil)}=R_{(2)}$; Worst day is $R_{(1)}$. For policy $k$ with daily revenue $R_{d,k}$, define
\[
\operatorname{Regret}_k
=\frac1{31}\sum_{d=1}^{31}
\left(\max_{\ell\in\mathcal K}R_{d,\ell}-R_{d,k}\right),
\]
where $\mathcal K$ contains exactly the eight laminar policies in Table~\ref{tab:pjm-realdata}. The benchmark is their daily best revenue, not an optimum under perfect information. Regret therefore ranks policies in the reverse order of mean revenue and is not an optimization gap.}

For reformulated scenarios $\{(p_j,b^j)\}_j$, use the perfect-information bound
\[
U_{\rm PI}=\sum_jp_j\max_{I\in\mathcal I}\sum_{i\in I}\max\{a_i,b_i^j\}.
\]
Since $S\cup T_j\in\mathcal I$ and $S\cap T_j=\varnothing$, each scenario's feasible revenue is at most the corresponding maximum, giving $\mathrm{OPT}\le U_{\rm PI}$. Compute each maximum by weighted matroid greedy, omitting negative-weight items. Use the policy's own reformulated distribution, including the mixture where appropriate.

The first three July days were used for implementation checks, without retuning prices, quotas, or risk parameters; this is not an untouched confirmatory test sample.
}
\end{document}